\documentclass[11pt]{article}
\usepackage{iftex}
\ifpdf\else
\ifXeTeX\else
\PassOptionsToPackage{dvipdfmx}{graphicx}
\PassOptionsToPackage{dvipdfmx}{xcolor}
\PassOptionsToPackage{dvipdfmx}{hyperref}

\fi
\fi
\usepackage[T1]{fontenc}
\usepackage[utf8]{inputenc}
\usepackage{lmodern}
\usepackage{amsmath,amssymb,amsthm,mathtools}
\usepackage{aliascnt}
\usepackage{authblk}
\usepackage{tikz,graphicx}
\usetikzlibrary{calc}
\usepackage[margin=1in]{geometry}
\usepackage{booktabs,array,microtype}
\usepackage{enumitem}
\usepackage[hidelinks]{hyperref}
\usepackage[capitalise,nameinlink,noabbrev]{cleveref}

\newtheorem{main}{Theorem}
\newtheorem{lem}{Lemma}[section]
\newcommand{\para}[1]{\par\smallskip\noindent\textbf{#1.}\enspace\ignorespaces}
\newcommand{\miss}{\overline e}
\newcommand{\cl}{\mathcal K}
\newcommand{\pos}[1]{\bigl(#1\bigr)_+}
\DeclareMathOperator{\dist}{dist}
\DeclareMathOperator{\Var}{Var}
\setlist{topsep=.4em,itemsep=.25em,parsep=0pt,leftmargin=2em}

\begin{document}
	\title{The exact maximal anti-Ramsey function for odd cycles of length at least seven
		\thanks{Leilei Zhang's work was supported by the National Natural Science Foundation of China (Grant Nos. 12601664, 12571365), JSPS KAKENHI (Grant No.~25KF0036), the Hubei Provincial Natural Science Foundation of China (Grant No.~2025AFB309), the China Postdoctoral Science Foundation Grant (No.~2025M773113), and the Fundamental Research Funds for the Central Universities, Central China Normal University (Grant No.~CCNU24XJ026).}}
	
	\author[1]{Changlong Shen\footnote{Email: \texttt{clshen2019@foxmail.com}.}}
	\author[2]{Leilei Zhang\footnote{Email: \texttt{mathdzhang@163.com}.}}
	
	\affil[1]{\small School of Mathematics and Statistics, Changsha University of Science and Technology, Changsha, China}
	\affil[2]{\small Faculty of Environment and Information Sciences, Yokohama National University, Yokohama, Japan}
	\date{}
	\maketitle
	\vspace{-2.5em}
	\begin{abstract}
		Let $f(n,e,H)$ be the least number of colors needed to color the edges of an $n$-vertex graph with at least $e$ edges so that every copy of $H$ is rainbow. For each fixed $k\ge3$ and all sufficiently large $n$, we determine $f(n,e,C_{2k+1})$ for every $\lfloor n^2/4\rfloor<e\le\binom n2$. 
	\end{abstract}
	
	\section{Introduction}
	
	An edge-colored graph is \emph{rainbow} if its edges have distinct colors. Burr, Erd\H{o}s, Graham and S\'os~\cite{begs} asked how few colors suffice to make every copy of a given graph $H$ rainbow. Following Buci\'c, Chen and Ma~\cite{bcm}, we denote this minimum over all $n$-vertex graphs with at least $e$ edges by $f(n,e,H)$. Deleting edges preserves the coloring condition, so we may require exactly $e$ edges.
	
	For $1\le e\le\lfloor n^2/4\rfloor$, a bipartite graph gives $f(n,e,C_{2k+1})=1$. Burr, Erd\H{o}s, Graham and S\'os~\cite{begs} conjectured that adding just one edge to this threshold raises the minimum to $n^2/8+o(n^2)$ for every fixed $k\ge3$. For $k\ge4$, Buci\'c, Chen and Ma~\cite[Theorem~1.2]{bcm} proved that
	\[
	f(n,e,C_{2k+1})=\frac e2+\frac n2\sqrt{e-\frac{n^2}{4}}+o(n^2)
	\qquad\text{for }\ \lfloor n^2/4\rfloor<e\le\binom n2.
	\]
	Shahab~\cite{sh} and Plasma AI~\cite{plasma} proved the conjecture for $C_7$. Davis~\cite{exact} determined the exact minimum and all extremal graphs for $1\le e-\lfloor n^2/4\rfloor\le cn$ and $7\le2k+1\le cn$, for some absolute $c>0$ and all sufficiently large $n$. In this range two cliques sharing one vertex suffice after deleting edges from the larger clique if necessary.
	
	At higher densities a different construction is needed for $C_7$. Plasma AI~\cite[Theorem~1.3]{plasma} joined five cliques in succession. For fixed $0<s<1/2$ and $e=\lfloor(1/2-3s^2+4s^3)n^2\rfloor$, Davis~\cite{walks} proved that this gives the asymptotically optimal value $e-s^3n^2+o(n^2)$. We determine the exact minimum over the entire range of edge counts for every fixed odd cycle of length at least seven.
	
	\subsection{Main results}
	Throughout, $\lfloor n^2/4\rfloor<e\le\binom n2$. Let
	\[
	M=\binom n2-e,\qquad
	q=\left\lfloor\frac{n+1}{2}-\sqrt{e-\frac{n^2}{4}+\frac14}\right\rfloor .
	\]
	Thus $M$ counts missing edges. Among pairs of cliques on $n$ vertices sharing one vertex and having at least $e$ edges in total, $q$ is the largest possible order of the smaller clique. Reusing colors on this clique saves $\binom q2$ colors. We write $T=e-\binom q2$ for the resulting number of colors.
	
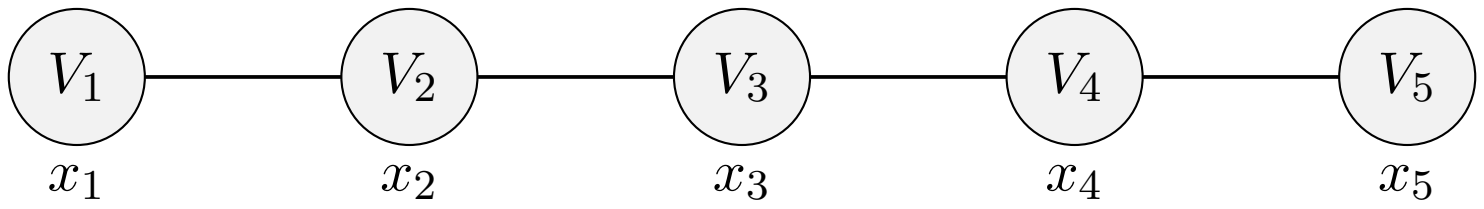
\begin{figure}[ht]
		\centering
		\begin{tikzpicture}[x=2.2cm,y=1cm]
			\draw[line width=.7pt] (1,0)--(5,0);
			\foreach \i in {1,...,5}{
				\node[draw,fill=black!5,circle,minimum size=9mm,inner sep=1pt] at (\i,0) {$V_{\i}$};
				\node[below] at (\i,-.45) {$x_{\i}$};}
		\end{tikzpicture}
		\caption{Each line denotes a complete join between consecutive cliques.}\label{fig:five}
	\end{figure}

	\begin{samepage}
		For $C_7$, let $x_i=|V_i|$, where $V_1,\ldots,V_5$ are the cliques in Figure~\ref{fig:five}. Put
		\[
		S_5=\max\left\{\binom{x_1}2+\binom{x_5}2+\min\{x_1x_2,x_4x_5\}\right\},
		\]
		where the maximum is over nonnegative integers $x_1,\ldots,x_5$ satisfying
		\[
		\begin{gathered}
			x_1+x_2+x_3+x_4+x_5=n,\qquad x_3\ge2,\quad x_2\ge x_5,\quad x_4\ge x_1,\\
			(x_1+x_2)(x_4+x_5)+x_3(x_1+x_5)\le M .
		\end{gathered}
		\]
	\end{samepage}
	
	The last inequality bounds the number of missing edges. Section~\ref{constructions} gives an $O(n^2)$ procedure for computing $S_5$. We use $\mathbf1_{\{P\}}$ for the indicator of a condition $P$.
	
	\begin{main}\label{main7}
		For all sufficiently large $n$ and every $\lfloor n^2/4\rfloor+1\le e\le\binom n2$,
		\[
		f(n,e,C_7)=e-\max\left\{
		\binom q2,\ S_5,\
		\mathbf1_{\{M\ge n-3\}}+2\mathbf1_{\{M\ge2n-8\}}+\mathbf1_{\{M\ge2n-4\}}
		\right\}.
		\]
	\end{main}
	
	For example, let $n$ be a sufficiently large multiple of $16$ and let $M=n^2/8$. The five cliques of orders $(1,3,8,3,1)n/16$ save $n^2/64-n/16$ colors. The two cliques save only $\binom q2=(3/16-\sqrt2/8)n^2+O(n)$ colors, where $3/16-\sqrt2/8<1/64$. For each fixed odd length at least nine, the two-clique construction is within two colors of the minimum for all sufficiently large $n$.
	
	\begin{main}\label{mainlong}
		Let $k\ge4$ be fixed. For all sufficiently large $n$ and every $\lfloor n^2/4\rfloor+1\le e\le\binom n2$,
		\[
		f(n,e,C_{2k+1})=e-\binom q2-
		\begin{cases}
			1 & \text{if } M=n-3\ \text{or }4n-24\le M\le4n-21,\\
			2 & \text{if } 2n-8\le M\le2n-7\ \text{or }3n-15\le M\le3n-13,\\
			0 & \text{otherwise}.
		\end{cases}
		\]
	\end{main}

	Theorem~\ref{mainlong} determines the exact value throughout the range considered by Buci\'c, Chen and Ma~\cite[Theorem~1.2]{bcm}. For the ten exceptional edge counts, $n\ge12800+400(2k+1)$ suffices, as shown in Section~\ref{explicitlong}. Excluding all other exceptions requires $n$ sufficiently large in terms of $k$.
	
	\subsection{Approach and notation}
	Call two distinct edges \emph{compatible} if some $C_{2k+1}$ contains both. A pairwise compatible family needs a different color on each edge. For a coloring with $f$ colors we call $e-f$ its \emph{saving}. Omitting one edge from a count reduces the saving by at most one. Thus if all but $a$ edges are pairwise compatible, then $e-f\le a$.
	
	We use the lemmas in Section~\ref{common} to prove the two lower bounds. For $C_7$ (Section~\ref{seven}) we recover the five cliques from near equality in the weighted inequalities of Davis~\cite{walks} and count repeated colors to control the rounding of their orders. We treat the two ends of the density range separately. For longer cycles (Section~\ref{long}) we delete vertices of small degree, count compatible edges in the remaining graph and restore the deleted vertices. Section~\ref{constructions} gives the matching constructions for both theorems.
	
	All graphs are finite and simple. We use the notation of~\cite{bcm}. For $G=(V,E)$ of minimum degree $\delta$ and $A\subseteq V$, write $N_A(x)=N(x)\cap A$, $d_A(x)=|N_A(x)|$ and $\miss(A)=\binom{|A|}2-e(G[A])$. For disjoint $A,B$, let $e(A,B)$ count the edges between them. The length $\ell(P)$ of a path is its number of edges. We set $\dist(x,y)=\infty$ if no path joins $x$ and $y$, and use $\binom t2=t(t-1)/2$ also for real $t$.
	
	\section{Preliminary lemmas}\label{common}
	We consider sequences of graphs with $n\to\infty$ and pass to subsequences when needed. Estimates for vertices in a specified set are uniform over that set. In a sequence of path choices, the internal vertices of each new path must avoid all previously chosen vertices. Unless stated otherwise, a path of a specified length in a dense set may be chosen to avoid any $2(2k+1)$ other vertices. We often use the following observation. Suppose the minimum degree in the set tends to infinity and paths of length $d$ exist between any two distinct vertices after excluding any $4(2k+1)$ other vertices. For $d\le j\le 2k+1$, first extend one end greedily by $j-d$ steps, avoiding the other end and the forbidden vertices. Then join the new end to the other end by a path of length $d$ avoiding the vertices already used and the forbidden vertices.
	
	\subsection{Two almost complete subgraphs}
	
	\begin{lem}\label{half}
		Fix $k\ge3$. Suppose $n^2/4<e=n^2/4+o(n^2)$, $\delta(G)\ge n/2-o(n)$ and every pairwise compatible family has size at most $n^2/8+o(n^2)$. Then there are disjoint sets $A,B$ of order $n/2+o(n)$ each such that every vertex of either set has only $o(n)$ nonneighbors in its own set and only $o(n)$ neighbors in the other.
	\end{lem}
	\begin{proof}
		It suffices to find a partition into two sets of order $n/2+o(n)$ with $o(n^2)$ missing edges inside the parts. There are then $o(n^2)$ edges across the partition. If the total number of missing internal edges and present crossing edges is $h>0$, discard all vertices incident with more than $\sqrt h$ of them. This discards at most $2\sqrt h=o(n)$ vertices and gives both bounds simultaneously.
		
		Suppose every two vertices can be joined by a path of length three avoiding any $2k-3$ others. Fix $p$ and set $A=N(p)$. The edges meeting $A$ but avoiding $p$ are pairwise compatible. Two of them either meet or can be joined through $p$, giving a path of length two or four. Extend it to length $2k-2$ and close it in three steps. If $r$ is the number of these edges, then
		\[
		|A|(\delta-1)\le r+e(G[A])\le2r\le n^2/4+o(n^2).
		\]
		As $|A|\ge\delta$, we get $|A|=n/2+o(n)$ and $e(G[A])=n^2/8+o(n^2)$. The other side has $e-r-|A|=n^2/8+o(n^2)$ edges, as required.
		
		Otherwise there are two vertices whose neighborhoods $X,Y$, after removing the two vertices and a bounded forbidden set, have no edge between them. Both sets have order at least $n/2-o(n)$. If they are disjoint, only $o(n)$ vertices lie outside $X\cup Y$, so the minimum degree makes both sets almost complete and we can assign the remaining vertices arbitrarily. If they meet, a common vertex has no neighbor in $X\cup Y$. Hence $|X\cup Y|\le n/2+o(n)$ and $X\cap Y$ is an independent set of order $n/2+o(n)$. The edges from this set to its complement form a cut of size at least $n^2/4-o(n^2)$.
		
		Take a maximum cut $(P,Q)$. Both parts have order $n/2+o(n)$. Moving any vertex to the other part cannot increase the cut, so each vertex has at least $\delta/2$ neighbors across it. Call a vertex good if it misses at most $\sqrt{|P||Q|-e(P,Q)}$ vertices in the other part. By counting missing edges, all but $o(n)$ vertices are good.
		
		Suppose some $u$ has $(s+o(1))n$ good neighbors in $P$ and $(t+o(1))n$ in $Q$, with $s,t>0$. Retain the crossing edges with good ends avoiding $u$ and meeting $N(u)$. Since $1/2\le s+t\le1$, their number is
		\[
		\bigl((s+t)/2-st+o(1)\bigr)n^2\ge (3/16-o(1))n^2 .
		\]
		For two disjoint retained edges, label them $ab,cd$ so that $a,c$ are on one side and $au\in E$. Join $a,c$ by $auyc$, choosing a good neighbor $y$ of $u$ on the other side adjacent to $c$, and join $b,d$ in two steps through a good vertex. For incident edges with free ends $a,c$ on the same side, use $ayuwzc$. Choose good neighbors $y,w$ of $u$ on the opposite side and the side of $a$, respectively, with $ay\in E$, then choose a common good neighbor $z$ of $w,c$ on the opposite side. Each choice has linearly many possibilities.
		
		If no such vertex exists along any subsequence, the maximum internal degree is $o(n)$, so every vertex misses only $o(n)$ vertices across the cut. Take an internal edge $uv$ in $P$, say, which exists since $e>n^2/4$. Retain the crossing edges avoiding $u,v$ whose end in $Q$ is adjacent to both. There are $n^2/4-o(n^2)$ such edges. For two disjoint ones, join their ends in $Q$ through $uv$ and their ends in $P$ in two steps. For incident ones with free ends $a,c$ in $P$, use $ayuvzc$ with $y,z\in Q$. For free ends in $Q$, use $auvc$ with $vc$ replaced by a three-edge crossing path.
		
		In either case we have seven-cycles through every two retained edges. In the first case each cycle has an auxiliary crossing edge with good ends, and in the second every vertex has almost full crossing degree. Replace such an edge by a three-edge crossing path with new good internal vertices, repeating $k-3$ times. Thus the retained edges are pairwise compatible, a contradiction.
	\end{proof}
	
	For the two sets in Lemma~\ref{half}, order the remaining vertices by $\min\{d_A(v),d_B(v)\}$ in decreasing order. Pass to a subsequence on which the first two such numbers divided by $n$ have limits, using zero for a missing entry. We call a vertex outside $A\cup B$ \emph{mixed} if it has $\Omega(n)$ neighbors in each set. If at most one vertex is mixed, assign each other remaining vertex to the set in which it has more neighbors. Each assigned vertex has $o(n)$ neighbors on the other side and hence $n/2-o(n)$ neighbors on its own side. Since only $o(n)$ vertices were assigned, both conclusions of Lemma~\ref{half} still hold.
	
	\begin{lem}\label{mixed}
		Under the hypotheses of Lemma~\ref{half}, let $A,B$ be two sets as in its conclusion. If some vertex $z$ outside $A\cup B$ is mixed, then $e(A,B)=0$. If also $V=A\cup B\cup\{z\}$, then at least $e-\binom q2$ edges are pairwise compatible.
	\end{lem}
	\begin{proof}
		Suppose $xy$ is a crossing edge with $x\in A$ and $y\in B$. In $A$ retain each edge $aa'$ avoiding $x$ that can be oriented with $az,a'x\in E$. In $B$ retain each edge $bb'$ avoiding $y$ that can be oriented with $bz,b'y\in E$. For edges on opposite sides use the seven-cycle
		\[
		a\,z\,b\,b'\,y\,x\,a'\,a .
		\]
		Replacing $xa'$ by a path of length $2k-5$ in $A$ yields the required cycle. Within either side every pair of vertices has $n/2-o(n)$ common neighbors. Hence two edges on that side are compatible, by joining their free ends in $2k-1$ steps if they meet, and by paths of lengths $2$ and $2k-3$ if they are disjoint.
		
		Pass to a subsequence on which $d_A(z)/n\to\alpha$ and $d_B(z)/n\to\beta$. Then $0<\alpha,\beta\le1/2$ and $\alpha+\beta\ge1/2$. Only $o(n^2)$ edges of $G[A]$ incident with a neighbor of $z$ fail the orientation condition, since $x$ misses only $o(n)$ neighbors in $A$. The same holds in $B$. Thus the number of retained edges divided by $n^2$ tends to
		\[
		\frac{\alpha+\beta-\alpha^2-\beta^2}{2}>\frac18 .
		\]
		Indeed, $\alpha(1-\alpha)\ge\alpha/2$ and $\beta(1-\beta)\ge\beta/2$. Equality in both would require $\alpha=\beta=1/2$, in which case the displayed limit is $1/4$. This contradicts the hypothesis.
		
		If $V=A\cup B\cup\{z\}$, let $b=\min\{|A|,|B|\}$. Since $e(A,B)=0$, we have $e\le\binom{n-b}2+\binom{b+1}2$ and hence $b+1\le q$. In the larger side together with $z$, every pair has linearly many common neighbors. All its edges are therefore pairwise compatible, and number at least $e-\binom{b+1}2\ge e-\binom q2$.
	\end{proof}
	
	\subsection{Two lemmas on families of sets}
	
	In both lemmas, certain unordered pairs of distinct indices are specified. We say that two indices \emph{conflict} if they form such a pair.
	
	\begin{lem}\label{draw}
		Let $\{A_i\}$ be a finite family of measurable sets in a common measure space. Let $a_i$ be the measure of $A_i$, where $0<a_i<\infty$, and let $p_i\ge0$. Suppose that $A_i\cap A_j=\varnothing$ whenever $i,j$ conflict. Let $b_i$ be the measure of the union of the sets $A_j$ for which $j$ conflicts with $i$. Then we can remove indices of total cost at most
		\[
		\sum_i p_i\frac{b_i}{a_i+b_i}
		\le\frac12\sum_i p_i\sqrt{b_i/a_i}
		\]
		so that no two remaining indices conflict. Here removing $i$ costs $p_i$.
	\end{lem}
	
	\begin{proof}
		For a nonempty family, sample independently from the normalized measure on $\bigcup_i A_i$. With probability one, each set is eventually hit. Keep $i$ if $A_i$ is hit before any set whose index conflicts with $i$. Two conflicting indices cannot both be kept. Since $A_i$ is disjoint from the union defining $b_i$, the first sample in their union lies outside $A_i$ with probability $b_i/(a_i+b_i)$. The expected cost is therefore the first sum. The second bound follows from $a_i+b_i\ge2\sqrt{a_i b_i}$.
	\end{proof}
	
	\begin{lem}\label{rect}
		Let a graph on $C$ have $h$ missing edges, where $h\to\infty$. Let $X_i\subseteq C$ have size $\Theta(\sqrt h)$ uniformly in $i$. Suppose that each index conflicts with at least one other index. For every conflicting pair $i,j$, suppose that $X_i,X_j$ are disjoint, no edge joins them and $|X_i||X_j|=h-o(h)$ uniformly. Fix the sets $U,W$ of one such pair. Then the indices admit a partition into two classes with every conflicting pair meeting both classes. In the first class, each set and the union of all the sets differ from $U$ in $o(\sqrt h)$ vertices. The same holds for the second class with $W$ in place of $U$.
	\end{lem}

	\begin{proof}
		Let $X,Y$ be any conflicting pair. All but $o(h)$ missing edges run between $U$ and $W$. Choose $x\in X$ and $y\in Y$ independently and uniformly. With probability $1-o(1)$ they lie on opposite sides of $(U,W)$. This probability is at most $\max\{|X\cap U|,|X\cap W|\}/|X|$, by conditioning on $y$. Thus, after interchanging $X,Y$ if necessary, almost all of $X$ lies in $U$ and almost all of $Y$ in $W$. As $|X||Y|\sim |U||W|$, we get $|X\triangle U|+|Y\triangle W|=o(\sqrt h)$ uniformly. This classifies each set independently of the choice of partner.
		
		The first union contains $U$. Each additional vertex misses $\Omega(\sqrt h)$ vertices in $W$, by considering a conflict partner of a set containing it. These missing edges lie outside the pairs between $U,W$ and are counted at most twice, so there are $o(\sqrt h)$ additional vertices. The argument for the other union is identical.
	\end{proof}
	
	\section{Proof of Theorem~\ref{main7} for \texorpdfstring{$k=3$}{k = 3}}\label{seven}
	We prove the lower bound on $f(n,e,C_7)$, leaving the constructions to Section~\ref{constructions}. Suppose there are counterexamples with $n\to\infty$. For each, choose a coloring whose saving $e-f$ exceeds all three terms in the maximum in Theorem~\ref{main7}. Pass to a subsequence on which $e/n^2$ converges. We compare the five part sizes in Section~\ref{methods} and treat intermediate densities in Sections~\ref{stable} and~\ref{mid}. Sections~\ref{dense} and~\ref{threshold} handle limits $1/2$ and $1/4$, respectively.
	
	\subsection{Comparing the five clique sizes}\label{methods}
	The five-clique graph on $V_1,\ldots,V_5$ contains all edges within each part and between consecutive parts, and no others. For a choice of orders $x_1,\ldots,x_5$ with sum $n$, write $M_5$ for the number of missing edges and put
	\[
	P_1=\binom{x_1}2+\binom{x_5}2+x_1x_2,\qquad
	P_5=\binom{x_1}2+\binom{x_5}2+x_4x_5.
	\]
	The objective in $S_5$ is $\min\{P_1,P_5\}$. We first allow real sizes. Since $3x^2-4x^3$ increases from $0$ to $1/4$ on $[0,1/2]$, there is a unique $\sigma\in[0,1/2)$ with
	\[
	M/n^2=3\sigma^2-4\sigma^3.
	\]
	The symmetric choice $x_1=x_5=n\sigma^2$ and $x_1+x_2=x_4+x_5=n\sigma$ gives $M_5=M$ and $P_1=P_5=F_0$, where $F_0=n^2\sigma^3-n\sigma^2$.
	
	To measure deviations from symmetry, write
	\[
	x_1=X+H,\quad x_5=X-H,\quad x_1+x_2=Y+D,\quad x_4+x_5=Y-D.
	\]
	Then $x_3=n-2Y$. With $K=Y-2X$, expansion gives
	\begin{equation}\label{param}
		\begin{aligned}
			M_5&=Y^2-D^2+2X(n-2Y),\\
			P_1&=X(Y-1)+HD+(XD+KH),\\
			P_5&=X(Y-1)+HD-(XD+KH).
		\end{aligned}
	\end{equation}
	The conditions $x_2\ge x_5$ and $x_4\ge x_1$ together are equivalent to $K\ge |D|$. Under these conditions let
	\[
	t=Y-D^2/K,\qquad w_1=(1-D/K)/2,\qquad w_5=1-w_1,
	\]
	where both quotients are taken to be zero if $K=0$. Then $w_1,w_5\ge0$ and $2X\le t\le Y$. Since $(Y-t)K=D^2$, the terms in $H$ cancel in the weighted average, and \eqref{param} implies
	\[
	w_1P_1+w_5P_5=X(t-1),\qquad
	M_5=t^2+2X(n-2t)+(Y-t)(t-2X).
	\]
	Let $z=t-n\sigma$ and $\Delta=M-M_5+(Y-t)(t-2X)$. For $2t<n$, the second identity yields
	\[
	X=\frac{M-t^2-\Delta}{2(n-2t)}
	=n\sigma^2-\sigma z-\frac{(1+4\sigma)z^2+\Delta}{2(n-2t)}.
	\]
	Since $(n\sigma^2-\sigma z)(t-1)=F_0+\sigma z-\sigma z^2$, we obtain
	\begin{equation}\label{square}
		F_0+\frac{\sigma}{4}-X(t-1)
		=\sigma(z-1/2)^2+
		\frac{(t-1)\bigl((1+4\sigma)z^2+\Delta\bigr)}{2(n-2t)} .
	\end{equation}
	In particular, $S_5\le F_0+\sigma/4$ whenever $n\sigma\ge1$. Indeed, $F_0\ge0$ in this case. For feasible part sizes, $\Delta\ge0$ and $2t\le2Y\le n-2$. If the saving is positive, then $X(t-1)\ge\min\{P_1,P_5\}>0$, so $t>1$. The bound follows from \eqref{square}.
	
	\subsection{Stability at intermediate densities}\label{stable}
	
	Suppose $\sigma\to s\in(0,1/2)$. Taking $x_1=x_5=\lfloor n\sigma^2\rfloor$ and $x_1+x_2=x_4+x_5=\lfloor n\sigma\rfloor$ gives $e-f>S_5\ge(s^3-o(1))n^2$. Indeed, for $D=H=0$ in \eqref{param}, $M_5=Y^2+2X(n-2Y)$ is increasing in each variable while $2X<Y<n/2$, so rounding down first $X=n\sigma^2$ and then $Y=n\sigma$ preserves feasibility.
	
	We show that this asymptotic saving alone forces $G$ to differ in $o(n^2)$ edges from the five-clique construction on a partition satisfying
	\begin{equation}\label{proportions}
		\frac1n\bigl(|V_1|,|V_2|,|V_3|,|V_4|,|V_5|\bigr)
		=\bigl(s^2,s(1-s),1-2s,s(1-s),s^2\bigr)+o(1).
	\end{equation}
	
	\subsubsection{From walks to cycles}
	We need a spanning subgraph $H$ with $e-e(H)=o(n^2)$ in which the following test suffices for compatibility in $G$. Pair the ends of two distinct edges of $H$, one end from each edge in each pair, counting a common end twice. It suffices that the pairs be joined in $H$ by walks of lengths two and three, respectively.
	
	Fix small $\rho>0$ and apply Szemer\'edi's regularity lemma~\cite{sz} with $\varepsilon=\rho^3$ and at least $1/\varepsilon$ classes of equal size $N$. The number of classes is bounded in terms of $\rho$, so $N\to\infty$. Keep only edges of $\varepsilon$-regular pairs of density at least $\rho$ whose two ends each have at least $(\rho-\varepsilon)N$ neighbors in the opposite class in $G$. The exceptional set, edges within classes and irregular pairs cost $O(\varepsilon n^2)$ edges, sparse pairs at most $\rho n^2$. In each remaining pair fewer than $\varepsilon N$ vertices per class fail the degree condition, so the total loss is $O(\rho n^2)$.
	
	Any walk in $H$ of length three to five with distinct ends can now be replaced in $G$ by a path of the same length with the same ends, avoiding any ten other vertices. Use the classes of the walk in order, restricting the first and last internal positions to neighbors of the respective ends. At each internal position except the last, choose a vertex adjacent to at least a $(\rho-\varepsilon)$ fraction of the next candidate set and restrict that set to its neighbors. Each candidate set has size at least $(\rho-\varepsilon)^2N>\varepsilon N$. Regularity excludes at most $\varepsilon N$ choices at any step, leaving room to avoid all prescribed and previously used vertices even if a class recurs.
	
	For disjoint edges $ab,cd$, let the walks be $bxc$ and a three-step walk $P$ from $d$ to $a$. If $x\notin\{a,d\}$, complete $abxcd$ by replacing $P$. Otherwise by symmetry $x=a$, and we complete $bacd$ by replacing $P$ followed by $ab$. For incident edges $ba,ac$, we need only a five-step walk from $b$ to $c$, which we replace by a path avoiding $a$. If the three-step walk joins $a$ to itself, prepend $ba$ and append $ac$. Otherwise we have a three-step walk from $b$ to $c$, either directly or by extending the two-step walk from one of $b,c$ to $a$ by the other edge. Insert a step along an edge and back. This proves the test, and letting $\rho$ tend to zero sufficiently slowly gives the required edge count.
	
	\subsubsection{The weighted inequalities}
	Give $H$ nonnegative vertex weights $w_i$. Write $w(A)=\sum_{i\in A}w_i$, $Q_A=\sum_{ij\in E(H[A])}w_iw_j$, $W=w(V)$ and $Q=Q_V$. Let $\cl$ consist of all sets in which every two vertices, possibly equal, are joined in $H$ by walks of both lengths two and three. By Davis~\cite[Section~1]{walks}, if $0<r\le W$ bounds the weights of these sets, then $2Q\le r^2+(W-r)^2$. If $Q>W^2/4$, taking $r=W/2$ shows that a set $K\in\cl$ of maximum weight $m$ has $m>W/2$.
	
	For $K\subseteq B\subseteq V$, put $F=V\setminus B$, $\gamma=w(F)$, $\beta=w(B)-m$ and
	\[
	h=(m^2+\beta^2)/2-Q_B,\qquad b=\gamma^2/2-Q_F,\qquad
	D=(m^2+(W-m)^2)/2-Q.
	\]
	Let $\Gamma$ join distinct vertices of $F$ whenever a walk of length two or three joins them in $H$. With $z_+=\max\{z,0\}$ and $g_i=\pos{w(N_H(i)\cap B)-\beta}$, define
	\[
	\mathcal R=\min_{L\text{ a clique in }\Gamma}\sum_{i\in F\setminus L}w_i g_i ,
	\]
	allowing the empty clique. Davis~\cite[Section~2]{walks} proved
	\begin{equation}\label{weighted}
		\mathcal R\le\sqrt h\min\{\gamma/2,\sqrt b\},\qquad
		\mathcal R-b\le \gamma\sqrt D/2 .
	\end{equation}
	
	Take $w_i=1/n$ and $B=K$, so $Q=e/n^2+o(1)>1/4$ and $\gamma=1-m<1/2$. Retain all edges of $H[K]$ and all cut edges from $K$ to a minimizing clique. As in~\cite[Section~3]{walks}, these edges pass the compatibility test. For two cut edges pair their ends in $F$, using a two-step return walk if they coincide. The ends in $K$ admit either length. If just one edge crosses, its end in $F$ reaches either end of the other edge in three steps via the cut edge and a two-step walk. For two edges in $H[K]$ either pairing works. The retained edges therefore have distinct colors. As $\mathcal R$ is the weight of the discarded cut edges, $f/n^2\ge Q-Q_F-\mathcal R$ and hence
	\[
	s^3-o(1)\le Q_F+\mathcal R=\gamma^2/2+\mathcal R-b
	\le T_0:=\gamma(\gamma+\sqrt D)/2 .
	\]
	In particular $\gamma>0$ for large $n$. Since $D=1/2-Q-\gamma+\gamma^2\le(1/2-\gamma)^2$, we have $T_0\le \gamma/4<1/8$. The arithmetic--geometric mean inequality gives
	\[
	1/2-Q+4T_0=\gamma/2+\gamma/2+4T_0^2/\gamma^2\ge3T_0^{2/3}.
	\]
	Now $1/2-Q\to3s^2-4s^3$ and $3t^{2/3}-4t$ increases strictly on $[0,1/8]$. Thus $T_0\to s^3$ and the three summands must all tend to $s^2$. Hence
	\[
	\gamma\to2s^2,\qquad \sqrt D\to s(1-2s),\qquad
	\mathcal R-b=\gamma\sqrt D/2+o(1)\to s^3(1-2s)>0 .
	\]
	
	\subsubsection{Varying the weights}
	We show that the first bound in \eqref{weighted} is nearly tight as well. We first show that any nearly maximum set in $\cl$ is close to $K$.
	
	Indeed, take $L\in\cl$, put $p=m-w(L)$, $X=L\setminus K$ and $c=w(X)$. Use primes for the cut $B'=K\cup L$, with $F'=F\setminus X$. Since $w(B'\setminus L)=c+p$, any $j\in F'$ with $g'_j>p$ has a neighbor in $L$ and hence a three-step walk to each vertex of $X$. From a minimizing clique for the new cut discard vertices with $g'_j\le p$ and adjoin $X$. This gives a clique for the old cut. Since $0\le g_j-g'_j\le c-w(N_H(j)\cap X)$,
	\[
	\mathcal R\le\mathcal R'+p\gamma'
	+\sum_{j\in F'}w_j\bigl(c-w(N_H(j)\cap X)\bigr)
	\le\mathcal R'+p\gamma'+b-b',
	\]
	where the sum is $b-b'-(c^2/2-Q_X)$. Applying \eqref{weighted} to the new cut, with $D$ unchanged, gives
	\[
	\gamma\sqrt D/2+o(1)=\mathcal R-b\le(\gamma-c)(\sqrt D/2+p).
	\]
	In particular $c\sqrt D/2\le p\gamma+o(1)$ uniformly in $L$.
	
	Multiply the weights on $F$ by a fixed $t>1$ sufficiently close to $1$. For a new maximizing set $L$, compute $p$ and $c$ with the original weights. Its new weight is $m-p+(t-1)c\ge m$, so $p\le(t-1)c$. Choosing $(t-1)\gamma<\sqrt D/4$ gives $c=o(1)$, whence $w(K\triangle L)=2c+p=o(1)$. Thus the maximum weight is still $m+o(1)$. For the new cut at $L$, the quantities $\gamma,b,\mathcal R$ become $t\gamma,t^2b,t\mathcal R$, respectively, up to $o(1)$. Indeed, for the cut at $K$ these are the exact scaled values when we count discarded cut edges. Switching from $K$ to $L$ affects only edges incident with $K\triangle L$, of total weight $o(1)$, and a clique on either side restricts to a clique on the common outside vertices.
	
	With $m$ held fixed the scaled value $D(t)$ of $D$ is quadratic, with constant term $h$ and leading coefficient $b$. The true value differs by $o(1)$. Since $\mathcal R-tb$ stays bounded away from zero for $t$ close to $1$, the second bound in \eqref{weighted} gives
	\[
	P(t):=D(t)-4(\mathcal R-tb)^2/\gamma^2\ge-o(1),\qquad P(1)=o(1).
	\]
	Subtracting $tP(1)$ and dividing by $t-1$ yields
	\[
	h-4\mathcal R^2/\gamma^2\le tb(1-4b/\gamma^2)+o(1).
	\]
	By the first bound in \eqref{weighted}, the left side is both nonnegative and at least $(\mathcal R^2/b)(1-4b/\gamma^2)$. Here $b$ is bounded away from zero since $\mathcal R^2\le hb$, and $\mathcal R^2/b-tb$ is bounded away from zero since $\mathcal R-tb$ is. Hence $1-4b/\gamma^2=o(1)$ and $h-4\mathcal R^2/\gamma^2=o(1)$. Writing $b_*=s(1-s)$, we obtain
	\[
	b\to s^4,\qquad \mathcal R\to s^2b_*,\qquad h\to b_*^2.
	\]
	
	\subsubsection{Recovering the five parts}
	Return to the original cut at $K$. For $i\in F$ put $X_i=N_H(i)\cap K$, so $g_i=|X_i|/n$. Call nonadjacent vertices of $\Gamma$ conflicting, and let $Y_i$ be the union of the $X_j$ over all vertices conflicting with $i$. The sets $X_i,Y_i$ are disjoint with no edge between them, since otherwise a walk of length two or three would join conflicting vertices. In particular $g_iw(Y_i)\le\miss(K)/n^2\le h$, where missing edges are counted in $H$. Applying Lemma~\ref{draw} to the nonempty $X_i$ with measure $w$ and costs $w_i g_i$ leaves a clique in $\Gamma$ and gives
	\[
	\mathcal R\le\sum_{i\in F} w_i\frac{g_i h}{g_i^2+h}
	=\frac{\gamma\sqrt h}{2}
	-\sum_{i\in F} w_i\frac{\sqrt h\,(g_i-\sqrt h)^2}{2(g_i^2+h)}.
	\]
	The first term tends to $s^2 b_*$, so $\sum_{i\in F}(g_i-\sqrt h)^2=o(n)$. Thus on some $I\subseteq F$ with $|F\setminus I|=o(n)$ we have $|X_i|=(b_*+o(1))n$ uniformly. There is a conflict in $I$, since otherwise $\mathcal R=o(1)$.
	
	Fix a conflicting pair in $I$ and take its neighborhoods as $V_2,V_4$. Every conflicting pair in $I$ accounts for $(b_*^2+o(1))n^2$ missing edges, all but $o(n^2)$ of the $\miss(K)=hn^2-|K|/2$ missing edges in $H[K]$. Lemma~\ref{rect} partitions the vertices of $I$ involved in conflicts within $I$ into $V_1,V_5$. Their neighborhoods in $K$ differ from $V_2,V_4$, respectively, in $o(n)$ vertices. Removing either class leaves a clique in $\Gamma[I]$, so
	\[
	s^2 b_*+o(1)=\mathcal R\le b_*\min\{|V_1|,|V_5|\}/n+o(1).
	\]
	Since $|F|/n\to2s^2$, each class has size $(s^2+o(1))n$.
	
	No edge joins $V_1$ to $V_5$ in $H$. Such an edge would give its end in $V_1$ a three-step walk to every vertex of $V_5$, since any two vertices of $V_5$ have a common neighbor in $V_4$. This would leave it no conflict partner in $I$. As $Q_F\to s^4$, the two outer parts therefore lack only $o(n^2)$ internal edges. Set $V_3=K\setminus(V_2\cup V_4)$ and distribute the remaining $o(n)$ vertices arbitrarily. The counts inside $K$ and $F$ and the neighborhood estimates across the cut now give \eqref{proportions} and the claimed $o(n^2)$ changes, first for $H$ and hence for $G$.
	
	If $d=o(n^2)$ edges must be changed in $G$, call a vertex \emph{typical} when at most $\sqrt d$ changes meet it. At most $2\sqrt d=o(n)$ vertices are atypical. Thus any fixed number of typical vertices have all but $o(n)$ vertices as common neighbors in each part to which all should be adjacent.
	
	\subsection{The exact bound at intermediate densities}\label{mid}
	
	Write $a=s^2$, $b=s(1-s)$ and $c=1-2s$ for the limiting proportions in \eqref{proportions}, and let $\lambda=s/(2c)$. We first show that
	\begin{equation}\label{eq:roundall}
		S_5\ge F_0-(s/4+o(1))n.
	\end{equation}
	
	\subsubsection{Two choices of integer sizes}
	Fix $X=\lfloor n\sigma^2\rfloor$ in \eqref{param}. Let $Y$ be the first integer above $2X$ for which
	\[
	R=Y^2+2X(n-2Y)-M>0.
	\]
	At $Y=n\sigma$ the expression equals $2(X-n\sigma^2)(n-2n\sigma)\le0$, of magnitude $O(n)$. Its derivative $2(Y-2X)$ is asymptotic to $2scn$ there and increases thereafter. Thus $Y=n\sigma+O(1)$ and $R=O(n)$. Applying \eqref{square} with $D=0$ and $t=Y$ gives
	\[
	X(Y-1)=F_0+\lambda R+o(n).
	\]
	Replacing $Y$ by $Y-1$ and taking $D=H=0$ gives a feasible construction saving $X(Y-1)-X$ colors. Alternatively, keep $Y$, take $D=\lceil\sqrt R\rceil$ and round $-XD/K$ to a nearest integer $H$. Then $M_5\le M$, and $D,H=O(\sqrt n)$, so both choices give the proportions in
	\eqref{proportions} and satisfy $K\ge|D|$, $n-2Y\ge2$ for large $n$. Since $|XD+KH|\le K/2$,
	$X/K\to 2\lambda$ and $D^2=R+O(\sqrt n)$, the second saving is at least
	\[
	X(Y-1)+HD-K/2=X(Y-1)-2\lambda R-K/2+o(n).
	\]
	The mean of the two savings is at least $F_0-X/2-K/4+o(n)=F_0-Y/4+o(n)$, proving \eqref{eq:roundall}.
	
	\subsubsection{Placing the exceptional vertices}
	Call an edge between $V_i$ and $V_j$ an edge of type $ij$, allowing $i=j$. First consider only edges with typical ends. Those in $V_2\cup V_3\cup V_4$ together with those of type $12$ are pairwise compatible. For disjoint edges, join two ends in the middle three parts through a typical vertex of $V_3$. The remaining ends have part indices differing by at most three, so join them in three steps, repeating a part if needed. For incident edges join the free ends in five steps. These paths can use fresh typical vertices since each part has linear order and each typical vertex has $o(n)$ discrepancies.
	
	The same holds with $45$ replacing $12$. Thus within the union of these families, colors can repeat only in pairs of types $12,45$. Apart from $o(n^2)$ edges, the union omits only edges inside $V_1$ and $V_5$. Since $e-f\ge(s^3-o(1))n^2$ and $s^3-a^2=ab$, at least $(ab-o(1))n^2$ such pairs occur, accounting for all but $o(n^2)$ typical edges of each type.
	
	Let $T_i$ consist of the typical vertices in $V_i$, requiring also for $i=1,5$ that they meet a paired edge. This last restriction removes only $o(n)$ vertices, each accounting for $(b+o(1))n$ unpaired edges. Choose $\varepsilon\to0$ slowly enough that $\varepsilon^2 n\to\infty$, only $o(\varepsilon^2n)$ vertices lie outside the $T_i$, and each typical vertex has $o(\varepsilon^2 n)$ discrepancies.
	
	Say that a vertex \emph{sees} a set if it has at least $\varepsilon n$ neighbors there. Call $T_1\cup T_2$, $T_3$ and $T_4\cup T_5$ the left, middle and right, respectively. A vertex $p$ outside the $T_i$ seeing the right has no neighbor $\xi\in T_1$. Otherwise take paired edges $\xi i,jr$ with $i\in T_2$, $j\in T_4$, $r\in T_5$. There are common neighbors $w$ of $p,r$ on the right outside $\{j\}$ and $z$ of $i,j$ in $T_3$, giving the forbidden cycle $\xi pwrjzi\xi$. The symmetric restriction holds on the left.
	
	Keep the $T_i$ fixed. Assign each remaining vertex seeing both sides or neither side to $V_3$. One seeing both has neighbors in neither outer set $T_1,T_5$ and sees both $T_2,T_4$. Assign a vertex seeing the left but not the right to $V_2$ if it sees the middle, and to $V_1$ otherwise. Use the symmetric rule on the right.
	
	Compare $G$ with the construction on the new parts of sizes $x_1,\ldots,x_5$. Let $L$ count its edges missing from $G$ and $L^+$ the extra edges of $G$. Thus $M-M_5=L-L^+$. The assignment gives each vertex only $O(\varepsilon n)$ extra edges, and the typicality bounds give $L=o(\varepsilon^2n^2)$.
	
	\subsubsection{Counting unpaired edges and missing pairs}
	Choose $\kappa\to0$ with $\varepsilon=o(\kappa)$. Call a vertex ordinary if it meets at most $\kappa n$ missing edges. Only $O(\varepsilon L/\kappa)=o(L)$ extra edges meet nonordinary vertices, since at most $2L/(\kappa n)$ vertices are nonordinary. Errors of order $o(L)$ are taken to be zero if $L=0$.
	
	No edge $pq$ joins ordinary vertices $p\in V_1\cup V_2$ and $q\in V_4\cup V_5$. Indeed, among the original paired edges $\xi i,jr$, at most $O(n)$ pairs meet $p,q$, and at most $2\kappa n^2$ others lack $\xi p$ or $qr$, since each outer vertex occurs in at most $n$ pairs. A remaining pair yields the forbidden cycle $\xi pqrjzi\xi$ through a common neighbor $z\in T_3$ of $i,j$. Thus extra edges with ordinary ends have type $13$ or $35$.
	
	Set $C=V_2\cup V_3\cup V_4$. Temporarily omit edges within $V_1$ and $V_5$. We also omit the following $o(L)$ edges.
	\begin{itemize}
		\item Omit extra edges meeting nonordinary vertices. Mark vertices meeting more than
		$\varepsilon n/4$ missing edges, and omit all edges with two marked ends. There are $O((L/(\varepsilon n))^2)=o(L)$ such edges.
		\item Omit edges at vertices in $V_3$ seeing none of the three sets. Each has degree
		$O(\varepsilon n)$ and meets $\Omega(n)$ missing edges.
		\item Omit edges of type $12$ at vertices in $V_1$ with at most $2\kappa n$ neighbors in $T_2$,
		and symmetrically for $45$. There are $O(L/n)$ such vertices, each accounting for $O(\kappa n)$ edges.
	\end{itemize}
	
	Among the remaining edges, only types $12$ and $45$ can share a color, one edge of each type. To prove this, call the endpoints of remaining edges active and use fresh internal vertices in the $T_i$ for auxiliary paths. Each active vertex in $C$ sees $T_3$ or sees both $T_2,T_4$. Each active outer vertex has more than $2\kappa n$ neighbors in $T_2$ or $T_4$ on its own side, by the last omission rule or by ordinariness. Consequently any two active vertices, except possibly outer vertices on opposite sides, can be joined in three steps. Choose neighbors in the same or consecutive parts from these sets, using typicality to make them adjacent. All pairs admit five steps by first moving into $C$ at both ends. This settles incident edges.
	
	For disjoint edges we need a two-step connection leaving ends that admit three steps.
	\begin{itemize}
		\item An edge in $G[C]$ has an unmarked end. Join it in two steps to an end in $C$ of the other
		edge. Indeed, it misses at most $\varepsilon n/4$ other vertices in $T_3$ and in at least one of $T_2,T_4$.
		\item If neither edge lies in $G[C]$ and one has type $13$ or $35$, join its ordinary end in
		$V_3$ to the other edge's outer end. The former misses at most $\kappa n$ vertices in either $T_2$ or $T_4$.
		\item For two edges of type $12$, join their ends in $V_2$ as in the first case if either is
		unmarked. Otherwise both outer ends are unmarked and have a common neighbor in $T_2$. The case of $45$ is symmetric.
	\end{itemize}
	
	Let $U_1$ count all pairs in $V_1\times V_2$ except the retained edges of type $12$ sharing a color with a retained edge of type $45$. In particular, $U_1$ includes missing and omitted pairs. Define $U_5$ symmetrically. If $\xi\in V_1$ has an ordinary neighbor $p\in V_3$, every pair $\xi i$ with $i\in T_2$ contributes to $U_1$. Indeed, for any remaining $jr$ of type $45$, with $j\in V_4$, the vertex $r$ has more than $2\kappa n$ neighbors in $T_4$, and $j$ sees $T_3$. Hence we can choose $w\in T_4$ adjacent to $p,r$ and $z\in T_3$ adjacent to $i,j$, avoiding all other vertices, giving $\xi pwrjzi\xi$ whenever $\xi i$ is an edge. Each such $\xi$ thus contributes $(b+o(1))n$ pairs but meets only $O(\varepsilon n)$ extra edges. Applying this on both sides gives
	\[
	L^+\le o(L)+O(\varepsilon)(U_1+U_5).
	\]
	
	Among the remaining edges the saving equals the number of repeated colors, namely $x_1x_2-U_1=x_4x_5-U_5$. Adding at most $\binom{x_1}2+\binom{x_5}2+o(L)$ for the omitted edges gives
	\[
	e-f\le\min\{P_1-U_1,P_5-U_5\}+o(L).
	\]
	Since $K\sim scn$ and $D=o(n)$, we have $t\sim sn$ and $w_1,w_5=1/2+o(1)$. By \eqref{square},
	\[
	w_1P_1+w_5P_5\le F_0+\sigma/4-(\lambda+o(1))(L-L^+).
	\]
	Taking the weighted average of the two bounds and using $e-f>S_5$ and \eqref{eq:roundall} now gives
	\[
	(\lambda-o(1))L+(1/2-o(1))(U_1+U_5)\le(s/4+o(1))n.
	\]
	Thus $L\le(c/2+o(1))n$ and $U_1+U_5\le(s/2+o(1))n$. Since $|T_2|,|T_4|\sim bn$ and $s/2<b$, every outer vertex meets a retained paired edge into $T_2$ or $T_4$ on its own side. Consequently no outer vertex has an ordinary neighbor in $V_3$, so all extra edges meet nonordinary vertices and $L^+=o(L)$.
	
	\subsubsection{Adjusting the construction}
	Any two vertices of $C$ have at least $|T_3|-2-L\ge(c/2-o(1))n$ common neighbors in $T_3$, as their missing pairs to other vertices there are distinct. Each outer vertex has at least $(b-s/2-o(1))n$ neighbors in $T_2$ or $T_4$ on its own side. Thus all edges of $G[C]$ together with all edges from $V_1$ to $C$ are pairwise compatible. For disjoint edges join two ends in $C$ through $T_3$. Join the other ends in three steps, choosing a neighbor in $T_2$ at each outer end and in $T_3$ at each end in $C$. For incident edges use five steps as before. The same holds on the right.
	
	Suppose $\xi\in V_1$ has an extra neighbor $p\in V_3\cup V_4\cup V_5$. Take paired edges $\xi i,jr$ with $i\in V_2$, $j\in V_4$, $r\in V_5$. If $p=r$, close $i\xi rj$ through three vertices of $T_3$. If $p=j$, close $i\xi jr$ through $T_4,T_3,T_3$ in that order. Both cycles are forbidden. Thus $p\notin\{j,r\}$, and $p,r$ have no common neighbor $w\in V_4\setminus\{j\}$, since $\xi pwrjzi\xi$ is forbidden for a fresh common neighbor $z\in T_3$ of $i,j$. For every $w\in V_4\setminus\{p,j\}$ at least one of $pw,rw$ is therefore missing. For $p\in V_5$ this forces $U_5\ge x_4-1$, impossible. Thus there are no edges of type $15$, and an extra edge at $V_1$ forces at least $x_4-2$ missing edges of types $34,44,45$. Symmetrically one at $V_5$ forces at least $x_2-2$ missing edges of types $12,22,23$.
	
	For each outer part meeting an extra edge, move one vertex of $V_3$ into the neighboring part in the comparison construction, keeping $G$ fixed. The two counts of missing edges above are disjoint, each at least $(b-o(1))n$. Moving a vertex into $V_2$ increases $M_5$ by $x_4-x_1$, and moving one into $V_4$ costs $x_2-x_5$, with one additional missing edge if both moves are made. Each cost is $(b-a+o(1))n$, so the total fits within $M-M_5=L-L^+$ since $a>0$ and $L^+=o(L)$. All part size constraints hold by \eqref{proportions}.
	
	By compatibility on the right, $e-f$ is at most $P_1$ plus the number of extra edges at $V_1$. If this number is positive, the move into $V_2$ increases $P_1$ by $x_1\sim an$, more than $L^+=o(n)$. The other move leaves $P_1$ unchanged. The symmetric argument applies to $P_5$. Thus the new construction saves at least $e-f$ colors, contradicting $e-f>S_5$.
	
	\subsection{Almost complete graphs}\label{dense}
	
	Suppose $M=o(n^2)$ and pass to a subsequence on which $M/n$ converges in $[0,\infty]$. Put
	\[
	C=\{v:d(v)\ge0.9n\},\qquad F=V\setminus C,\qquad h=\miss(C).
	\]
	Then $(0.1n-1)|F|\le2M$, so $|F|=o(n)$. For each $i\in F$ write $X_i=N_C(i)$ and $d_i=|X_i|$. We call the edges between $C$ and $F$ crossing edges. Two vertices $i,j\in F$ conflict if $\dist(i,j)>3$. In particular, conflicting vertices have disjoint neighborhoods in $C$ with no edges between them.
	
	\subsubsection{Which crossing edges can share a color?}
	Any two vertices of $C$ have at least $0.8n-|F|$ common neighbors in $C$. The following arguments work whenever this number is $\Omega(n)$. In particular we may join prescribed ends in $C$ by paths in $G[C]$ of any length from two to five by extending from one end and using a common neighbor for the last two steps.
	
	The edges of $G[C]$ are pairwise compatible, using a path of length five for incident edges and paths of lengths two and three for disjoint edges. The same length-five argument applies to crossing edges at a common vertex of $F$. Consider a crossing edge $ia$ with $d_i\ge2$ and an edge $pq$ in $G[C]$. Unless $X_i=\{p,q\}$, choose $a'\in X_i\setminus\{a\}$ so that $\{a,a'\}\ne\{p,q\}$. If $aia'$ meets $pq$, close the path with four edges. Otherwise use two paths of length two.
	
	Now let $ia,jb$ be crossing edges with $i\ne j$, $d_i\ge2$, $d_j\ge3$ and $\dist(i,j)\le3$. If $a=b$, extend $iaj$ to distinct new ends in $C$, first at $i$ and then at $j$, and close with three edges. For $a\ne b$, take a shortest $i,j$-path $P$. We can extend it by one edge at each end to include both prescribed edges, then close it in $C$ with $5-\ell(P)$ edges. Indeed, use $ia,jb$ whenever $P$ avoids $C$. For $\ell(P)=3$, the sets $X_i,X_j$ are disjoint, and only the first internal vertex can lie in $X_i$. Extend at $i$ by $ia$ unless $a$ is this vertex, in which case use any other neighbor in $X_i$. Proceed similarly at $j$. Finally, if $P$ has length two through $C$, we may rechoose its middle vertex. If $b\in X_i$, take $aibjb'$ with $b'\in X_j\setminus\{a,b\}$. Otherwise take $a'izjb$ for $z\in X_i\cap X_j$, using $a'=a$ unless $a=z$, when any other vertex of $X_i$ works.
	
	For $I\subseteq F$ with all $d_i\ge3$, let $\rho(I)$ be the minimum cost of deleting vertices from $I$ to remove all conflicts, where deleting $i$ costs $d_i$. Discarding the corresponding crossing edges leaves the others at $I$ pairwise compatible with one another and with all edges of $G[C]$. For $i\in I$ let $Y_i$ be the union of the $X_j$ over $j\in I$ conflicting with $i$, and $y_i=|Y_i|$. All $d_i y_i$ edges between $X_i$ and $Y_i$ are missing, so $d_i y_i\le h$.
	
	For any positive $z_i$ with $z_i z_j\ge1$ on conflicts, apply Lemma~\ref{draw} to $X_i\times[0,1/z_i]$ with costs $d_i$, using counting measure times Lebesgue measure. Each rectangle has measure $d_i/z_i$ and all rectangles conflicting with it lie in $Y_i\times[0,z_i]$. Thus
	\begin{equation}\label{denseprice}
		\rho(I)\le\sum_{i\in I}\frac{d_i z_i^2y_i}{d_i+z_i^2y_i}
		\le\frac12\sum_{i\in I}z_i\sqrt{d_i y_i}.
	\end{equation}
	
	\subsubsection{Recovering integer sizes}
	In both cases where $M/n$ has limit greater than two, we will show that $h\to\infty$, $|F|=o(\sqrt h)$, every vertex of $F$ has a conflict, and uniformly
	\[
	d_i=\Theta(\sqrt h)\quad(i\in F),\qquad d_i d_j\sim h\quad\text{on conflicts}.
	\]
	We first show why these facts suffice. Clearly $F\ne\varnothing$ in a counterexample. By Lemma~\ref{rect}, $F$ splits into two classes $L_1,L_5$ of sizes $x_1,x_5$ with all conflicts across the classes. For $s=1,5$ put
	\[
	\mathcal X_s=\bigcup_{i\in L_s}X_i,\qquad U_s=|\mathcal X_s|.
	\]
	Then $U_s=\Theta(\sqrt h)$ and $U_s-d_i=o(\sqrt h)$ for $i\in L_s$. Two vertices of the same class therefore have a common neighbor. An edge across the classes would put its first end within distance three of the entire opposite class, leaving it no conflict. Thus there are no such edges.
	
	After we discard the edges of $G[F]$, each repeated color occurs on exactly two crossing edges at conflicting vertices. Let $p$ be the number of such pairs. It suffices to choose
	\[
	\begin{gathered}
		x_5\le x_2\le U_1,\qquad x_1\le x_4\le U_5,\qquad
		\min\{x_1x_2,x_5x_4\}\ge p,\\
		x_2x_4-x_1x_2-x_5x_4\le h-e(C,F).
	\end{gathered}
	\]
	Indeed $x_3=|C|-x_2-x_4\sim n$. The last inequality ensures that the five cliques have at least $e$ edges, since the three middle cliques together span $\binom{|C|}2-x_2x_4$ edges. The saving is at least $\binom{x_1}2+\binom{x_5}2+p\ge e-f$.
	
	Let $\mathcal H\subseteq\mathcal X_1\times\mathcal X_5$ be the union of $X_i\times X_j$ over conflicts $i\in L_1,j\in L_5$. Each row misses only $o(\sqrt h)$ entries, since its index belongs to some $X_i$ and $i$ has a conflict. The same holds for columns. Every entry is a missing edge, counted twice only if both ends belong to $\mathcal X_1\cap\mathcal X_5$.
	
	Put $\Delta_s=U_s-p/x_s\ge0$ and $\Delta=\Delta_1+\Delta_5$. Some conflict $i,j$ satisfies
	\[
	U_1-d_i+U_5-d_j\le\Delta .
	\]
	For $p=0$ this is immediate. Otherwise choose a monochromatic pair uniformly. If $p_i$ pairs use $i$, then $p_i\le d_i$, so the expected degree into $C$ on side $s$ is at least $\sum_{i\in L_s}p_i^2/p\ge p/x_s$. This proves the assertion. Since $X_i,X_j$ are disjoint, the overlap of the two unions has size at most $\Delta$ and also $o(\sqrt h)$. The complement of $X_i\times X_j$ is covered by at most $\Delta$ rows and columns. Counting omitted entries and double counts gives
	\[
	h\ge U_1U_5-o(\sqrt h)\Delta .
	\]
	
	Start with $x_2=U_1,x_4=U_5$. If $\Delta\ge2$, assume $\Delta_1\ge\Delta/2$ by symmetry and reduce $x_2$ by $\min\{\lfloor\Delta_1\rfloor,U_1-x_5\}\ge\Delta/4$, since $x_5=o(U_1)$. This preserves $x_1x_2\ge p$ and decreases $x_2x_4-x_1x_2-x_5x_4$ by at least $(U_5-x_1)\Delta/4$, enough by the last display and $e(C,F)\le x_1U_1+x_5U_5$.
	
	If $\Delta<2$, at most one row or column is needed and no edge is counted twice. A row misses at most $\sum_{j\in L_5}(U_5-d_j)$ entries by the conflict covering that row. The analogous column bound uses $L_1$. Hence $U_1U_5-h\le x_1U_1+x_5U_5-e(C,F)$ and no reduction is needed.
	
	\subsubsection{A superlinear number of missing edges}
	
	Suppose $M/n\to\infty$. Let $\alpha=n\sigma$, $\tau=n\sigma^2$. Then $M=(3-4\sigma)\alpha^2$, $\alpha^2=n\tau$, $\tau\to\infty$ and $\tau=o(\alpha)$. We use the symmetric case $D=H=0$ of \eqref{param} and
	\eqref{square} twice, first for rounding and then to bound the saving.
	
	Take $X$ nearest to $\tau$ and $Y=2X+\sqrt{M-2nX+4X^2}$, so $M_5=M$. Rounding $X$ changes the radicand from $(\alpha-2\tau)^2$ by $O(n)=o(\alpha^2)$, giving $Y-\alpha=O(n/\alpha)=O(1/\sigma)$. In \eqref{square} we have $t=Y$, $\Delta=0$ and $Y/(n-2Y)=O(\sigma)$. Thus $X(Y-1)=F_0+O(1/\sigma)$. Rounding $Y$ down preserves feasibility since $2X<\lfloor Y\rfloor=o(n)$. As $1/\sigma=\alpha/\tau=o(\alpha)$, we get
	\begin{equation}\label{smallerr}
		e-f\ge S_5\ge X(\lfloor Y\rfloor-1)\ge\alpha\tau-o(\alpha).
	\end{equation}
	
	Put $\lambda=\max\{8,\sqrt h\}$, $t_i=d_i/\lambda$ and
	\[
	P=\{i\in F:t_i>4\},\qquad L=F\setminus P,\qquad
	m=|L|,\qquad J=\{i\in L:t_i>1/4\}.
	\]
	On conflicts $t_i t_j\le1$, so no vertex of $P$ conflicts with any vertex of $P\cup J$. All vertices there have $d_i\ge3$. We may therefore discard $G[F]$, all crossing edges at $L\setminus J$ and $\rho(J)$ crossing edges at $J$, leaving pairwise compatible edges. Write
	\[
	R=\sum_{i\in L\setminus J}d_i+\rho(J),\qquad
	e-f\le R+e(G[F])\le4m\lambda+O(\tau^2),
	\]
	where $|F|=O(M/n)=O(\tau)$. By \eqref{smallerr} and $\lambda=O(\alpha)$ we have $m=\Theta(\tau)$ and $\lambda=\sqrt h=\Theta(\alpha)$.
	
	Let $\varepsilon=1/2-R/(m\lambda)$. Substituting $y_i\le\lambda/t_i$ in \eqref{denseprice} gives, for every admissible choice of $z_i$ on $J$,
	\begin{equation}\label{norm}
		m(1/2-\varepsilon)
		\le\sum_{i\in L\setminus J}t_i+\sum_{i\in J}\frac{t_i z_i^2}{t_i^2+z_i^2}
		\le\sum_{i\in L\setminus J}t_i+\frac12\sum_{i\in J}z_i .
	\end{equation}
	We can omit the term of any vertex without a conflict in $J$. With $z_i=1$ we have $1/2-t_i/(1+t_i^2)=(t_i-1)^2/(2+2t_i^2)$ on $J$ and $1/2-t_i\ge1/4$ elsewhere in $L$. Thus
	\[
	\sum_{i\in L}(t_i-1)^2\le34m\varepsilon,\qquad
	\sum_{i\in L\setminus J}t_i\le m\varepsilon,
	\]
	and $m\varepsilon\ge1/2$ if any term can be omitted on $J$.
	
	Two more choices in \eqref{norm} bound the number of edges incident with $L$. First take $z_i=1/t_i$, allowed since $t_i t_j\le1$ on conflicts. On $J$ we have $1/(2t_i)=1-t_i/2+(t_i-1)^2/(2t_i)\le1-t_i/2+2(t_i-1)^2$, and elsewhere in $L$ we have $t_i\le1-t_i/2$. Summing gives $e(C,L)=\lambda\sum_{i\in L}t_i\le m\lambda(1+138\varepsilon)$.
	
	Next put $b=m^2/2-e(G[L])$. We claim $b\ge m^2(1/4-2\varepsilon)$. We may assume $b<m^2/4$ and $\varepsilon<1/8$. By~\cite[Lemma~3.1]{bcm}, $G[L]$ has a set of $r\ge m/2+\sqrt{m^2/4-b}$ vertices at pairwise distance at most three. On this set take $z_i=z$ and off it $z_i=1/z$, for $0<z\le1$. There are no conflicts inside the set, so
	\[
	m(1/2-\varepsilon)\le m\varepsilon+
	\tfrac12\inf_{0<z\le1}\{rz+(m-r)/z\}
	=m\varepsilon+\sqrt{r(m-r)}\le m\varepsilon+\sqrt b .
	\]
	Squaring proves the claim.
	
	Return to \eqref{square}, now with the real parameters $X=m/2$, $Y=\lambda+m/2$, $D=H=0$. We have
	\[
	M_5=\lambda^2+m(n-m)-m\lambda+m^2/4,\qquad XY=m\lambda/2+m^2/4.
	\]
	Each vertex of $P$ misses at least $0.1n-|F|$ vertices of $C$. Counting missing edges in $C$, in $L$ and from $F$ to $C$, we obtain
	\[
	\begin{aligned}
		M&\ge\lambda^2+b-m/2+m(n-m-|P|)-e(C,L)+(0.1n-|F|)|P|\\
		&\ge M_5+0.05n|P|-O(m\lambda\varepsilon+m).
	\end{aligned}
	\]
	Since $Y=\Theta(\alpha)=o(n)$, dropping the nonnegative square terms in \eqref{square} gives, for some $c>0$,
	\[
	X(Y-1)\le F_0+\sigma/4-\frac{Y-1}{2(n-2Y)}(M-M_5)
	\le\alpha\tau-c\alpha |P|+O(m^2\varepsilon)+o(\alpha),
	\]
	where $\alpha^2/n=\tau=\Theta(m)$. On the other hand,
	\[
	e-f\le R+m^2/2-b+|F||P|
	\le XY-m\lambda\varepsilon+O(m^2\varepsilon+m|P|).
	\]
	As $m=o(\alpha)$, comparison with \eqref{smallerr} forces $|P|+m\varepsilon=o(1)$. Consequently $P=\varnothing$, $t_i=1+o(1)$ uniformly, $J=F$ and each vertex of $F$ has a conflict. The argument for recovering integer sizes now gives $e-f\le S_5$.
	
	\subsubsection{The case \texorpdfstring{$M/n\to c$ with $2<c<\infty$}{M/n tending to a finite
			limit greater than two}}
	
	Since $M=O(n)$, we have $|F|=O(1)$. For any fixed integer $2\le r<c$ take $x_1=\lfloor r/2\rfloor$, $x_5=\lceil r/2\rceil$,
	\[
	x_2=\left\lfloor\sqrt{(M-rn)x_5/x_1}\right\rfloor,\qquad
	x_4=\left\lfloor\sqrt{(M-rn)x_1/x_5}\right\rfloor,\qquad x_3=n-r-x_2-x_4 .
	\]
	These sizes are feasible since $x_2,x_4=\Theta(\sqrt n)$ and $M_5\le rn+x_2x_4\le M$. Thus
	\[
	e-f\ge S_5\ge\sqrt{\lfloor r^2/4\rfloor(M-rn)}-O(1).
	\]
	
	Pass to a subsequence on which $|F|$ is fixed and every $d_i/\sqrt n$ converges in $[0,\infty]$. Let $I$ consist of the vertices with finite positive limits and put $r=|I|$. Vertices with infinite limit can conflict only with those with limit zero, since $d_i d_j\le h=O(n)$ on conflicts. Discarding $G[F]$, the $o(\sqrt n)$ crossing edges at the latter vertices and $\rho(I)$ crossing edges at $I$ leaves pairwise compatible edges. Each vertex outside $I$ in $F$ misses at least $0.09n$ vertices of $C$. Hence
	\[
	e-f\le\rho(I)+o(\sqrt n),\qquad
	h\le M-rn-0.09n|F\setminus I|+O(\sqrt n).
	\]
	
	We show that $\rho(I)\le\sqrt{\lfloor r^2/4\rfloor h}$. If there are no conflicts, $\rho(I)=0$. If the graph of conflicts on $I$ is bipartite with positive class sizes $a,b$, use $z_i=\sqrt{b/a}$ on the first class and $\sqrt{a/b}$ on the second in \eqref{denseprice}, obtaining $\rho(I)\le\sqrt{abh}$.
	
	Otherwise each missing edge $pq$ of $C$ contributes at most $r-1$ to $\sum_{i\in I}d_i y_i$. Indeed, a contributing index has $p$ or $q$ in $X_i$, and the indices containing a given vertex form an independent set in the conflict graph. Two such sets cannot cover $I$. By
	\eqref{denseprice} with $z_i=1$ and Cauchy--Schwarz,
	\[
	\rho(I)\le\tfrac12\sqrt{r\sum_{i\in I}d_i y_i}
	\le\tfrac12\sqrt{r(r-1)h},
	\]
	where $r(r-1)/4<\lfloor r^2/4\rfloor$ since $r\ge3$.
	
	The construction with two outer vertices gives $e-f=\Omega(\sqrt n)$, so $r\ge2$, $h=\Omega(n)$ and $r<c$. Comparing the bounds for this $r$ forces $h\sim(c-r)n$, $F=I$ and a bipartition with $ab=\lfloor r^2/4\rfloor$. For the bipartite choice of $z_i$, the two bounds in \eqref{denseprice} and $\sqrt{abh}$ are all within $o(\sqrt n)$ of $\rho(I)$. Each gap is a sum of nonnegative terms. Hence $d_i y_i\sim h$ and $2\sqrt{d_i z_i^2 y_i}/(d_i+z_i^2y_i)\to1$ for each $i$. In particular every vertex has a conflict and $d_i\sim z_i\sqrt h$. Since $z_i z_j=1$ on conflicts, we can again recover integer sizes and obtain $e-f\le S_5$.
	
	\subsubsection{The case \texorpdfstring{$M/n\to c\le2$}{M/n tending to a limit at most two}}
	
	Pass to a subsequence on which the three smallest degrees divided by $n$ converge. Three vertices of degree $o(n)$ would account for $3n-o(n)$ missing edges. Delete the at most two vertices of degree $o(n)$, leaving a graph $H$ with $\delta(H)=\Omega(n)$ and $O(n)$ missing edges. In $H$ we can join two vertices by a path of length three while avoiding a bounded number of other vertices, since there is an edge between their available neighborhoods of linear size. Extending first from one end gives paths of lengths four and five as well.
	
	Incompatible edges of $H$ must therefore be disjoint, with neither an edge nor a two-edge path joining their endpoint sets. The four endpoints account for at least $4+2(|V(H)|-4)=2|V(H)|-4$ missing edges, since each other vertex misses both ends of one edge. This forces $H=G$ and leaves only $o(n)$ missing edges among the other vertices. Each of these has degree $n-o(n)$ and hence a common neighbor with every vertex of $H$. Thus only the original four endpoints can occur in an incompatible pair, and they span just the two given edges. In this case $e-f\le1$ and $M\ge2n-4$.
	
	We may now assume all edges of $H$ are pairwise compatible. If $H=G$ this suffices. If only $x$ was deleted, the edges at $x$ are pairwise compatible and $H$ has at most $n+o(n)$ missing edges. For $d(x)\le1$ we have $e-f\le1$ and $M\ge n-2$. Otherwise consider $xi$ and $pq\in E(H)$. Unless $N(x)=\{p,q\}$, choose $j\in N(x)\setminus\{i\}$ with $\{i,j\}\ne\{p,q\}$. If $ixj$ meets $pq$ or an edge joins them, close with four or three edges, respectively.
	
	Otherwise the pairs across $\{i,j\},\{p,q\}$ with at most six common neighbors in $H$ form a matching. Indeed, if $j$ forms such pairs with both $p,q$, count missing edges at $j$ and then from $p,q$ to $N_H(j)$. This gives at least $|V(H)|-1-d_H(j)+2(d_H(j)-6)=|V(H)|+d_H(j)-13$ missing edges, a contradiction since $d_H(j)=\Omega(n)$. The argument is symmetric in the four vertices. We can thus take a perfect matching avoiding these pairs and join its matched ends by paths of length two with distinct new internal vertices. This completes the seven-cycle. The sole possible exception, the edge within $N(x)$ when $d(x)=2$, costs at most one color and requires $M\ge n-3$.
	
	Finally suppose we deleted $x,y$. Let $X=N(x)\cap V(H)$, $Y=N(y)\cap V(H)$, $a=|X|\le b=|Y|$ and $\eta=\mathbf1_{\{xy\in E\}}$. Then
	\[
	M=2n-3-a-b-\eta+h',\qquad h'=\miss(V(H))=o(n).
	\]
	In particular $M\ge n-3$ and every two vertices of $H$ have $n-o(n)$ common neighbors there. Thus the crossing-edge arguments apply with $C=V(H)$.
	
	\para{At least two neighbors at $x$ and three at $y$}
	If $a\ge2$ and $b\ge3$, and $xy\in E$, discard only $xy$. When $X=\{i,i'\}$, the possible exception involving $xi$ and $ii'$ is resolved by taking $j\in Y\setminus X$ and closing $i'ixyj$ with three edges in $H$. If $xy\notin E$ but $\dist(x,y)\le3$, discard just the possible edge within $X$ when $a=2$. If $\dist(x,y)>3$, the sets $X,Y$ are disjoint with no edges between them, so
	\[
	e-f\le a,\qquad M\ge2n-3-a-b+ab=2n-4+(a-1)(b-1).
	\]
	Here we discarded the crossing edges at $x$. The tuple $(1,a,n-2-2a,a,1)$ saves $a$ colors and needs only $2n-4+(a-1)^2\le M$ missing edges.
	
	\para{The remaining degrees}
	Discard $xy$ if present and all crossing edges at $x$. At $y$, discard its crossing edges if $b\le1$, or the possible edge within $Y$ if $b=2$. For $b\le2$ we have $M\ge2n-8$. The cost is at most three unless $a=b=2$ and $\eta=1$. In that case $M=2n-8+h'$, so the four discarded edges are allowed if $h'\ge4$. For $b\ge3$ we have $a\le1$, and the cost $a+\eta$ suffices unless $a=\eta=1$ and $M<2n-8$, in which case $h'\le b-4$.
	
	In both exceptions $xy$ is present and $h'<2b$. If $a=b=2$, retain $xy$ after all. If $a=1$, say $X=\{i\}$, retain every edge except possibly $yi$. In both cases each retained crossing edge $yj$ lies on a path $ixyj$ with $i\in X\setminus\{j\}$. Four edges of $H$ close this path, so it remains to include any retained $pq\in E(H)$ together with $xy$ and, for $a=1$, the unique edge at $x$ into $H$.
	
	The pairs $\{i,j\}$ with $i\in X$, $j\in Y$ and $i\ne j$ form a connected graph on $X\cup Y$. If $pq$ meets this union, it cannot contain the whole union, since then $X=Y=\{p,q\}$ and $pq$ was discarded. Hence some pair meets $pq$ in exactly one vertex, and three edges close the resulting path. Otherwise an edge joins $\{p,q\}$ to $X\cup Y$, since $h'<2b$. Choose a pair containing its end in the union and complete $ixyj$ and $pq$ with that edge and two further edges. This proves the required bound in every case.
	
	\subsection{Near the bipartite threshold}\label{threshold}
	
	The two preceding cases leave only $g=e-n^2/4=o(n^2)$. Here $\binom q2\sim n^2/8$, so a coloring contradicts the required bound precisely when $f<\min\{T,e-S_5\}$. Put
	\[
	L=\sqrt{g+n/2}=\sqrt{n^2/4-M},\qquad m_0=n(1-2\sigma).
	\]
	Then $\sqrt{n/2}\le L=o(n)$ and $L^2=3m_0^2/4-m_0^3/(2n)$, so $m_0\sim2L/\sqrt3$.
	
	\subsubsection{Rounding and minimum degree}
	We first prove
	\begin{equation}\label{asymround}
		S_5\ge F_0-n/16-o(n).
	\end{equation}
	Let $W$ be a nearest integer to $W_0=3m_0-m_0^2/n$. Choose $x_3=m$ nearest to $m_0$ among the integers of the same parity as $n-W$, and let
	\[
	Y=(n-m)/2,\qquad X=(n+m-W)/4,\qquad K=Y-2X=W/2-m .
	\]
	Then $2X$ is an integer, $|m-m_0|\le1$ and $K\sim m/2$. Let $w=W_0-W$. Choose the least $D\ge0$ for which $Y+D$ is an integer and $M_5\le M$. By \eqref{param}, the latter condition is
	\[
	D^2\ge L^2+3m^2/4-mW/2
	=mw/2+(m-m_0)m_0^2/(2n)+3(m-m_0)^2/4 .
	\]
	The last two terms are $o(m)$ and the allowed values of $D$ have spacing one. Hence $D^2=m\max\{w,0\}/2+o(m)$.
	
	Choose $H$ nearest to $-XD/K$ subject to $X+H$ being an integer. Since $|H|=O(n/\sqrt m)=o(n)$, $X\sim n/4$ and $K>|D|$, the four sizes other than $x_3=m$ are positive integers satisfying the required inequalities. Moreover,
	\[
	|XD+KH|\le K/2=o(n),\qquad
	HD=-XD^2/K+O(D)=-n\max\{w,0\}/4+o(n).
	\]
	At $(m_0,W_0)$ we have $X=n\sigma^2$ and $Y=n\sigma$. In $8X(Y-1)=(n-W)(n-2)+m(W-2-m)$, rounding changes the first term by $(n-2)w$ and the second by $O(m)$. Thus \eqref{param} gives $\min\{P_1,P_5\}=F_0-n|w|/8+o(n)$, proving \eqref{asymround}.
	
	Delete any vertex $v$ of degree less than $n/2-10^4L$. With primes denoting the new parameters,
	\[
	(L')^2-L^2=n/2-d(v)-3/4,\qquad L'\le\sqrt2 L,\qquad L'-L>3000 .
	\]
	We still have $g'=o(n^2)$. Since $\sqrt{g'+1/4}-\sqrt{g+1/4}\ge L'-L$, we have $q'\le q-1$ and $T'-T\ge q-1-d(v)>0$.
	
	Also $m_0'-m_0\ge L'-L$, since $m\sqrt{3/4-m/(2n)}$ decreases when $n$ decreases and has derivative at most one in $m$ for $m=o(n)$. Consequently $n^2\sigma^3=(n-m_0)^3/(8n)$ drops by more than $2n$ upon deletion. Indeed, decreasing $n$ at fixed $m_0$ decreases this expression, and increasing $m_0$ by one decreases it by $(3/8+o(1))n$ throughout the interval. By
	\eqref{asymround} and \eqref{square}, $0\le n^2\sigma^3-S_5\le n$ at both orders. Hence $e-S_5$
	also increases. The restricted coloring uses at most $f$ colors and remains a counterexample.
	
	While the order is at least half its initial value, $g=o(n^2)$ holds uniformly by the two preceding cases. Since $L\le n$ and $L$ increases by more than $3000$ per deletion, the process stops before the order halves. Reusing the notation for the remaining graph, we have
	\begin{equation}\label{mindeg7}
		\delta(G)\ge n/2-10^4L,\qquad f<\min\{T,e-S_5\}.
	\end{equation}
	Expanding $e-n^2\sigma^3$ with $\sigma=(1-m_0/n)/2$ gives
	\begin{equation}\label{hbound}
		h=\max\{0,2(f-n^2/8)/n\}
		\le 3m_0/4+O(L^2/n)=\sqrt3 L/2+o(L).
	\end{equation}
	
	\subsubsection{The cut when there is no mixed vertex}
	Apply Lemma~\ref{half}. A single mixed vertex contradicts $f<T$ by Lemma~\ref{mixed} after assigning the other outside vertices as in Section~\ref{common}. Suppose first that there is no mixed vertex. Assign all remaining vertices to the side in which they have more neighbors. Write $a=|A|=n/2+D$, $b=|B|=n/2-D$. Let $m_v$ count the nonneighbors of $v$ other than itself on its own side and $d_\times(v)$ its neighbors across the cut. Both are $o(n)$ uniformly by Lemma~\ref{half} and the assignment rule. Write $\Delta_\times=\max_v d_\times(v)$ and $W=\miss(A)+\miss(B)$. Then
	\begin{equation}\label{cutid}
		L^2=D^2+e(A,B)-W .
	\end{equation}
	
	Suppose every two vertices are joined by a path of length three avoiding any three other vertices. The edges meeting $A$ are pairwise compatible. For disjoint edges, join two ends in $A$ by a path of length two there. For incident edges, extend their union to a path of length four. Close either path by three more edges. By symmetry $2f\ge e+e(A,B)$, so $e(A,B)=O(nL)$. The first case in the proof of Lemma~\ref{half} also gives a pairwise compatible family consisting of the edges meeting $N(p)$ and avoiding $p$, for every $p$. Counting them gives
	\[
	e(G[N(p)])\ge d(p)(\delta-1)-f\ge n^2/8-O(nL),\qquad
	d(p)(\delta-1)\le 2f.
	\]
	Hence $d(p)\le n/2+O(L)$ and only $O(nL)$ pairs in $N(p)$ are missing. As $p$ has $n/2+o(n)$ neighbors on its own side and only $O(nL)$ crossing edges exist, $d_\times(p)=O(L)$. The minimum degree now gives $|D|=O(L)$.
	
	Otherwise some two vertices, necessarily on opposite sides, admit no such path. Each has bounded crossing degree, since an available crossing neighbor distinct from the other endpoint allows two more steps on that side. Hence $|D|=O(L)$ by the minimum degree. Their neighborhoods on their respective sides, after removing forbidden vertices, omit only $O(L)$ vertices and have no edge between them. Thus $e(A,B)=O(L\Delta_\times)=o(nL)$.
	
	In both cases $m_v\le d_\times(v)+O(L)$ and $W\le e(A,B)+O(L^2)$. Whenever $e(A,B)=o(nL)$, comparing $f\ge\binom{n/2+|D|}2-W$ with \eqref{hbound} gives $|D|\le h+o(L)$. In particular $e(A,B)=\Omega(L^2)$, since otherwise \eqref{cutid} would give $L^2\le h^2+o(L^2)$ on a subsequence.
	
	\para{Bounded $\Delta_\times/L$}
	Here $m_v=O(L)$ and $W=O(e(A,B))$. Following Davis~\cite{exact}, pair internal edges of the same color on opposite sides. Each side is rainbow, so each edge belongs to at most one pair. Put $\epsilon=(L/n)^{1/8}$ and let $C_u$ consist of the crossing edges whose endpoint on the side of $u$ is adjacent to $u$. Call $u$ typical if $|C_u|\ge(1-\epsilon^2/2)e(A,B)$, and put $u$ in $A_0$ or $B_0$, according to its side, if $|C_u|\le\epsilon^2e(A,B)$. The identity
	\[
	\sum_u\bigl(e(A,B)-|C_u|\bigr)
	=\sum_v(m_v+1)d_\times(v)=O(L e(A,B))
	\]
	gives $|A_0|+|B_0|=O(L)$ and only $O(L/\epsilon^2)=o(n)$ atypical vertices.
	
	For $x\in A$ let $r_x$ count the edges $xu$ in $A$ with $u$ typical and with a partner $vw$ avoiding $B_0$. Only $O(L)$ vertices have $r_x\le\epsilon n$. Indeed, each such vertex meets $\Omega(n)$ unpaired edges or edges whose partners meet $B_0$, of which there are at most $f-e(G[B])+n|B_0|=O(nL)$ in total.
	
	If $xu$ is counted by $r_x$ and paired with $vw$, each $z\in N_B(x)$ is distinct from and nonadjacent to both $v,w$. Choose $yr\in C_u\cap C_w$ with $y\in A$ and both ends avoiding all specified vertices. There are at least $\epsilon^2 e(A,B)/2$ choices before excluding $O(L)$ edges, and $\epsilon^2 L\to\infty$. If $z=v$, complete $xvwry$ by two steps to $u$ inside $A$ and the edge $ux$. If $zv\in E$ and $z\ne w$, use $xzvwryux$. Both cycles contradict the pairing, and $v,w$ play symmetric roles.
	
	Thus for each $z$ there are at most $2\binom{m_z}2$ oriented partners $xu$ with $x\in N_A(z)$. Summing gives
	\[
	\sum_{x\in A}d_\times(x)r_x\le\sum_{z\in B}2\binom{m_z}2
	=O(LW)=O(L e(A,B)).
	\]
	Let $A_1$ consist of vertices with $r_x\le\epsilon n$ and $d_\times(x)\ge\epsilon L$. The vertices failing the first test account for $o(e(A,B))$ crossing edges by this bound, and those passing only the first test for $O(\epsilon L^2)$. Define $B_1$ symmetrically. Writing $x=|A_1|$ and $y=|B_1|$, both $O(L)$, we get $e(A,B)\le xy+o(e(A,B))$, whence $e(A,B)=O(L^2)$ and $|D|\le h+o(L)$.
	
	Put
	\[
	\tau=\min\{|A_0\cap A_1|,|B_0\cap B_1|\},\qquad
	a'=|A_0\setminus A_1|+\tau,\qquad b'=|B_0\setminus B_1|+\tau .
	\]
	Each $u\in A_0$ has at most $|C_u|/(\epsilon L)=O(\epsilon L)$ neighbors in $A_1$. Count missing pairs from $A_0\setminus A_1$ and any $\tau$ vertices of $A_0\cap A_1$ to $A_1$. Subtracting the diagonal and repetitions costs at most $\binom{\tau+1}2$. Adding the symmetric estimate gives $W\ge a'x+b'y-\tau^2-o(L^2)$.
	
	Of the $xn/2+o(nL)$ internal edges meeting $A_1$, at most $f-e(G[B])\le n(h+D)/2+o(nL)$ are unpaired. All partners except $o(nL)$ meet $B_0$, by the definition of $r_x$ and typicality. The symmetric statement holds for $B_1$. Partners meeting $B_0\setminus B_1$ number at most $(b'-\tau)n/2+o(nL)$. Those meeting $B_0\cap B_1$ must correspond to edges meeting $A_0\cap A_1$, up to $o(nL)$ exceptions, since only $O(L^2)$ edges lie within $A_0\cup A_1$. Thus they contribute at most $\tau n/2+o(nL)$ more. Consequently
	\[
	x\le h+D+b'+o(L),\qquad y\le h-D+a'+o(L).
	\]
	Since $x,y,a',b'\ge\tau$, we have
	\[
	\begin{aligned}
		e(A,B)-W
		&\le xy-a'x-b'y+\tau^2+o(L^2)\\
		&\le (x-b')_+(y-a')_++o(L^2)
		\le h^2-D^2+o(L^2).
	\end{aligned}
	\]
	Indeed the quadratic is nonpositive if $x\le b'$ or $y\le a'$, and otherwise the second inequality follows by expansion. This contradicts \eqref{cutid} and \eqref{hbound}.
	
	\para{Unbounded $\Delta_\times/L$}
	Pass to a subsequence on which $\Delta_\times/L\to\infty$. Take $p\in A$ with $d_\times(p)=\Delta_\times$, interchanging the sides if necessary. Our preliminary bounds imply $e(A,B)=O(L\Delta_\times)$ and $W=O(L\Delta_\times)=o(nL)$. Let $Z$ consist of the vertices in $A$ incident with crossing edges.
	
	For each $s\in Z\setminus\{p\}$, fix a crossing edge $sr$. In $A$ take the edges $uu'$ avoiding $p,s$ that can be oriented with $u\in N_A(p)$ and $u'\in N_A(s)$. In $B$ take the edges $vv'$ avoiding $r$ that can be oriented with $v\in N_B(p)$ and $v'\in N_B(r)$. These two families together are pairwise compatible, since edges from different sides lie on the seven-cycle $upvv'rsu'u$.
	
	Let $j$ count the vertices in $A\setminus\{p,s\}$ adjacent to neither $p$ nor $s$. Among the other vertices different from $p,s$, a pair that cannot be oriented as required must have both vertices missing $p$ or both missing $s$. There are at most $\binom{m_p}2+\binom{m_s}2=O(\Delta_\times^2)$ such pairs. In $B$ we lose at most $n+\Delta_\times m_r$ edges meeting $N_B(p)$ by requiring the other endpoint to be adjacent to $r$ and avoiding $r$. Hence
	\[
	f\ge\binom{a-j}{2}+b\Delta_\times-O(W+n+\Delta_\times^2).
	\]
	Since $W+n+\Delta_\times^2+nL=o(n\Delta_\times)$ and $a,b=n/2+O(L)$, comparison with
	\eqref{hbound} yields $m_s\ge j\ge(1-o(1))\Delta_\times$. Summing and using $\sum_v m_v=2W$
	gives $|Z|=O(L)$. Also $d_\times(s)\ge m_s-O(L)$, so all vertices of $Z$ have crossing degree $(1+o(1))\Delta_\times$. Each vertex of $B$ now has crossing degree at most $|Z|=O(L)$ and internal missing degree $O(L)$.
	
	Since $e(A,B)=\Omega(L^2)$ and $\Delta_\times=o(n)$, we have $|Z|\ge2$. Remove $Z$ from $A$, retaining the name $A$ for the remaining set. Now $e(A,B)=0$. Every $z\in Z$ has $(1/2+o(1))n$ neighbors in $A$ and $(1+o(1))\Delta_\times$ in $B$.
	
	\subsubsection{Two sides with no edges between them}
	For each vertex $z$ outside $A\cup B$ let $X_z=N_A(z)$ and $Y_z=N_B(z)$, with sizes $x_z$ and $y_z$. We first obtain a similar partition when the sets from Lemma~\ref{half} have two or more mixed vertices. Fix two such vertices $z,w$. In $A$ take all edges that admit an orientation $uu'$ with $u\in X_z$, $u'\in X_w$. In $B$ take all edges $vv'$ with $v\in Y_z$. These edges are pairwise compatible. Indeed, two such edges from opposite sides lie on the seven-cycle
	\begin{equation}\label{bridge}
		u z v v' b' w u' u,\qquad b'\in Y_w\cap N_B(v'),
	\end{equation}
	where $b'\ne v$ exists since $|Y_w|=\Omega(n)$ and $v'$ misses only $o(n)$ vertices in $B$.
	
	Assume $x_z\le x_w$. The number of eligible unordered pairs in $A$ is $x_zx_w-\binom{|X_z\cap X_w|+1}{2}$, after excluding equal endpoints and counting each pair in the intersection once. In $B$ there are $\binom{|B|}{2}-\binom{|B|-y_z}{2}$ eligible pairs. Only $o(n^2)$ pairs are missing. Comparing with \eqref{hbound} and using $x_z+y_z\ge n/2-o(n)$ yields
	\[
	x_z^2/2+x_z(x_w-x_z)
	\le x_zx_w-|X_z\cap X_w|^2/2
	\le (n/2-y_z)^2/2+o(n^2)\le x_z^2/2+o(n^2).
	\]
	Since $x_z=\Omega(n)$, we have $x_z=x_w+o(n)$, $x_z+y_z=n/2+o(n)$ and $|X_z\triangle X_w|=o(n)$. Interchanging the sides yields $|Y_z\triangle Y_w|=o(n)$.
	
	Pass to a subsequence on which the neighbor proportions of a fixed mixed vertex tend to $\alpha,\beta>0$, with $\alpha+\beta=1/2$. Fix $0<\eta<\min\{\alpha,\beta\}/2$. Let $Z$ consist of the outside vertices with at least $\eta n$ neighbors on each side. The estimates above hold uniformly for pairs in $Z$. For all other outside vertices the smaller neighbor count is $o(n)$ uniformly. Otherwise, along a further subsequence we could compare such a vertex with the fixed mixed vertex and deduce that it belongs to $Z$. Assign each vertex outside $A\cup Z\cup B$ to the side on which it has more neighbors. Both enlarged sides still satisfy Lemma~\ref{half}, so Lemma~\ref{mixed} yields $e(A,B)=0$. Let $X_z,Y_z$ now refer to the enlarged sides.
	
	Thus in both cases we have a partition $A,Z,B$ with $e(A,B)=0$ and
	\[
	2\le m=|Z|=o(n),\qquad
	x_z/n\to\alpha,\qquad y_z/n\to\beta,\qquad \alpha+\beta=1/2 .
	\]
	In the case $\Delta_\times/L\to\infty$, $\alpha=1/2$, $\beta=0$ and $y_z\sim\Delta_\times$. The cycle \eqref{bridge} is available even in this case, since every vertex of $B$ misses only $o(\Delta_\times)$ vertices there. In either case any two of the sets $X_z$ differ in $o(n)$ vertices, as do any two of the sets $Y_z$.
	
	Enlarge any of the families $E(G[A])$, $E(G[B])$ or the family from \eqref{bridge} by all edges $zu$ from $Z$ to a side such that $u$ has a second neighbor $w$ in $Z$. If $\beta=0$ omit all edges from $Z$ to $B$ and within $Z$. If $\beta>0$ include all of $G[Z]$. Only $o(nm)$ edges meeting $Z$ are omitted, by the symmetric difference bounds.
	
	These enlarged families remain pairwise compatible. In $G[A\cup Z]$ every two vertices have linearly many common neighbors in $A$, so two disjoint edges can be joined by paths of lengths two and three, and incident edges by a path of length five. The same holds in $G[B\cup Z]$ if $\beta>0$. For $zu$ with $u\in A$ and an edge $vv'$ of $B$, use
	\[
	u w b_1 v v' b_2 z u,\qquad b_1\in Y_w\cap N_B(v),\quad b_2\in Y_z\cap N_B(v').
	\]
	Even for $\beta=0$ each choice has $\Omega(\Delta_\times)$ possibilities. For $\beta>0$ we can also interchange the sides. For retained $zu$ and $sv$ with $u\in A$, $v\in B$, join $u$ to $s$ and $v$ to $z$ in two and three steps through their respective sides when $s\ne z$. When $s=z$, join $u$ to $v$ through another vertex of $Z$ in two and three steps.
	
	Let $Y=(n-m)/2$, $a=|A|=Y+D$ and $b=|B|=Y-D$. The saving $e-f$ is at most the number of edges outside any pairwise compatible family. Applying this observation to the first two enlarged families yields
	\[
	n^2/8-nh/2\le e-f\le \binom{\min\{a,b\}}2+o(nm)+O(m^2).
	\]
	Since $\min\{a,b\}=n/2-m/2-|D|$ and $m+|D|=o(n)$, expansion first yields $m+|D|=O(L)$ and then $|D|+m/2\le h+o(L)$.
	
	Let bars denote means over $Z$. Apply \eqref{param} to the real sizes $(a-\bar x,\bar x,m,\bar y,b-\bar y)$, so
	\[
	X+H=a-\bar x,\quad X-H=b-\bar y,\quad K=\bar x+\bar y-Y .
	\]
	Then $X\sim n/4$ and $K=o(n)$. Counting missing edges between the three parts yields $M_5=ab+2mX\le M$. As $M_5=n^2/4-D^2-m^2/4-mK$, \eqref{hbound} gives
	\begin{equation}\label{gap7}
		L^2\le D^2+m^2/4+mK,\qquad
		m(K-|D|)\ge L^2-(|D|+m/2)^2\ge L^2/4-o(L^2).
	\end{equation}
	Thus $K\ge |D|+\Omega(L)$ since $m=O(L)$, and the weights $w_1,w_5$ are bounded away from zero since $|D|=O(L)$.
	
	We now show that $\beta>0$. Suppose $\beta=0$. Average the number of edges outside the enlarged family from \eqref{bridge} over ordered pairs of distinct vertices $z,w\in Z$. The number of eligible unordered pairs in $A$ is at least
	\[
	x_zx_w-\binom{\min\{x_z,x_w\}+1}{2}
	\ge \frac12\left(\binom{x_z}2+\binom{x_w}2\right).
	\]
	Indeed, for $x_z\le x_w$ the difference is $(x_w-x_z)(3x_z-x_w+1)/4\ge0$, since $x_z/x_w\to1$ uniformly. At most $\binom{b-y_z}{2}$ edges in $B$ and $o(nL)$ edges meeting $Z$ are omitted. Consequently
	\[
	e-f\le \binom a2-
	\frac1m\sum_{z\in Z}\left(\binom{x_z}2-\binom{b-y_z}2\right)+o(nL).
	\]
	The summand equals $(x_z+y_z-b)(x_z+b-y_z-1)/2$. The first factor has mean $K+D$. By
	\eqref{mindeg7}, $x_z+y_z\ge n/2-10^4L-(m-1)$, so the first factor is at least $-O(L)$. Its mean
	absolute value is therefore at most $K+D+O(L)=O(K)$. The second factor divided by two is $n/2+o(n)$ uniformly. Expanding $\binom a2$ yields
	\[
	e-f\le n^2/8-n(K+m/2)/2+o(nK).
	\]
	Comparison with $e-f\ge n^2/8-nh/2$ first shows that $K=O(L)$ and then that $K+m/2\le h+o(L)$. As $K\ge |D|$, \eqref{gap7} implies $L^2\le (K+m/2)^2\le h^2+o(L^2)$, contrary to
	\eqref{hbound}.
	
	\subsubsection{Recovering integer clique sizes}
	We are left with $\alpha,\beta>0$. Let $\mathcal X=\bigcup_{z\in Z}X_z$ and $\mathcal Y=\bigcup_{z\in Z}Y_z$. Fix $z\in Z$. Keep the same edges in $B$ meeting $Y_z$ as before, but allow $w\ne z$ in \eqref{bridge} to depend on the edge $uu'$ in $A$. The resulting family is still pairwise compatible, since all edges in $A$ are pairwise compatible. For fixed $z,w$ the original family already contained
	\[
	(\alpha^2/2+\beta/2-\beta^2/2+o(1))n^2=(1/8+o(1))n^2
	\]
	edges. If $|\mathcal X\setminus X_z|=\Omega(n)$ along a subsequence, allowing $w$ to vary adds $\Omega(n^2)$ edges from $X_z$ to $\mathcal X\setminus X_z$. Indeed, each such edge is now eligible, whereas a fixed $X_w$ covers only $o(n)$ vertices of the latter set. This contradicts
	\eqref{hbound}. Thus $|\mathcal X\setminus X_z|=o(n)$ uniformly, and likewise $|\mathcal
	Y\setminus Y_z|=o(n)$.
	
	Let $d_A=|\mathcal X|-\bar x$, $d_B=|\mathcal Y|-\bar y$ and $d=d_A+d_B$. Retain the same edges meeting $Z$ as before. Write $p_z=|\mathcal X\setminus X_z|$ and let $c_z$ count the vertices of $X_z$ adjacent to no other vertex of $Z$. Both are $o(n)$ uniformly, since $c_z\le |X_z\setminus X_w|$ for $w\ne z$. Counting missing edges between $\mathcal X$ and $Z$ gives $\bar p=d_A$ and $(m-1)\sum_z c_z\le md_A$. Thus we omit at most $2d$ edges meeting $Z$, using the same count in $B$.
	
	An omitted edge inside $\mathcal X$ must have both ends in $\mathcal X\setminus X_z$ or both among the $c_z$ vertices. The mean number of such edges is at most
	\[
	\frac1m\sum_{z\in Z}\left(\binom{p_z}2+\binom{c_z}2\right)\le o(n)d_A.
	\]
	On the other side, $\Var(y_z)\le m^{-1}\sum_z(|\mathcal Y|-y_z)^2\le o(n)d_B$. Counting omitted edges and averaging gives
	\[
	\begin{aligned}
		e-f
		&\le \binom a2-\binom{|\mathcal X|}2
		+\frac1m\sum_z\binom{b-y_z}2+o(n)d\\
		&\le P_1-(\alpha-o(1))nd_A+o(n)d_B .
	\end{aligned}
	\]
	Indeed $\binom{|\mathcal X|}2-\binom{\bar x}2=(\alpha+o(1))nd_A$, the mean of $\binom{b-y_z}2$ is $\binom{b-\bar y}2+\Var(y_z)/2$, and $P_1=\binom a2-\binom{\bar x}2+\binom{b-\bar y}2$. Interchanging the sides gives the bound with $P_5$ and $\beta$. Taking the weighted average and using \eqref{asymround} gives, for some $c>0$,
	\[
	F_0-n/16-o(n)\le e-f\le w_1P_1+w_5P_5-cnd=X(t-1)-cnd .
	\]
	By \eqref{gap7}, $|D|/K\le1-\Omega(1)$, so
	\[
	(Y-t)(t-2X)=D^2(1-D^2/K^2)=\Omega(D^2),\qquad
	n-2t=m+2D^2/K=O(L).
	\]
	Since $t\sim n/2$ and $M_5\le M$, the right side of \eqref{square} is at least a positive constant times $(n/L)((t-n\sigma)^2+D^2)$. The preceding bounds therefore imply $d=O(1)$ and $(t-n\sigma)^2+D^2=O(L)$. Hence $D/K=o(1)$ and
	\[
	m=n-2t-2D^2/K=m_0+O(\sqrt L)\to\infty .
	\]
	
	Both $P_1$ and $P_5$ are at least $e-f-o(n)$, and their weighted average is at most $F_0+\sigma/4\le e-f+O(n)$. As both weights are bounded away from zero, \eqref{param} implies $2|XD+KH|=|P_1-P_5|=O(n)$. Thus $H=O(n/\sqrt L)=o(n)$. Since $X\sim n/4$ and $a-\bar x=X+H$, $b-\bar y=X-H$, we have $\alpha=\beta=1/4$. The weights tend to $1/2$. The weighted bound now becomes
	\[
	F_0-n/16-o(n)\le e-f\le F_0+\sigma/4-(1/8-o(1))nd.
	\]
	It follows that $d\le1/2+o(1)$.
	
	Consider the five parts
	\[
	A\setminus\mathcal X,\quad\mathcal X,\quad Z,\quad
	\mathcal Y,\quad B\setminus\mathcal Y .
	\]
	Since $e(A,B)=0$ and all neighbors of $Z$ outside $Z$ lie in $\mathcal X\cup\mathcal Y$, the graph $G$ is a spanning subgraph of the corresponding five-clique construction. Hence that construction has at most $M$ missing edges. The mean size of the two outermost parts is $X-d/2$, so $Y-2(X-d/2)=K+d>|D|$. Since $m\ge2$, all constraints defining $S_5$ hold. The number of missing edges from $Z$ to $\mathcal X\cup\mathcal Y$ is $md\le(1/2+o(1))m$. Any two vertices in $\mathcal X\cup\mathcal Y$ therefore have at least $(1/2-o(1))m$ common neighbors in $Z$.
	
	All edges meeting $Z$ are now among those retained above, so each is compatible with every other edge. If $uu'$ lies in $\mathcal X$ and $vv'$ in $B$ meets $\mathcal Y$ at $v$, choose $z\in Z$ adjacent to $u,v$ and then $w\in Z\setminus\{z\}$ adjacent to $u'$. Since $m\to\infty$, both choices are possible. The cycle \eqref{bridge} proves compatibility.
	
	Thus each repeated color occurs on exactly two edges, one in $A$ and one in $B$. Either one lies in an outermost part, or the two edges join the first two and the last two parts, respectively. With $x_1,\ldots,x_5$ denoting the five integer sizes in order, this gives
	\[
	e-f\le\binom{x_1}2+\binom{x_5}2+\min\{x_1x_2,x_4x_5\}\le S_5,
	\]
	contrary to \eqref{mindeg7}. This excludes the last possible sequence of counterexamples. The constructions in Section~\ref{constructions} give the reverse bound.
	
	\section{Proof of Theorem~\ref{mainlong} for \texorpdfstring{$k\ge4$}{k at least 4}}\label{long}
	Recall that $q$ is the largest integer at most $(n+1)/2$ with $\binom{n-q+1}2+\binom q2\ge e$. As $q<n/2$, putting $j=e-\binom{n-q}2-\binom{q+1}2$ gives
	\begin{equation}\label{jq}
		1\le j\le n-2q,\qquad M=q(n-q-1)-j.
	\end{equation}
	
	\subsection{Deletion and the structure of the remaining graph}\label{reduce}
	
	Fix $k\ge4$ and consider a coloring in which every $C_{2k+1}$ is rainbow. A coloring with $f\ge T$ already satisfies the lower bound, so suppose $f<T$. Whenever a vertex has degree $b<q$, delete it and restrict the coloring. Writing primes for the new parameters, we have
	\begin{equation}\label{del}
		e'=\binom{n-q}2+\binom q2+j+q-b,\qquad
		T'-T=\binom{q-1}2-\binom{q'}2+q-1-b\ge0 .
	\end{equation}
	Indeed, the binomial terms in $e'$ sum to at least $(n-1)^2/4-1/4$, and $j+q-b\ge2$. Thus $e'>(n-1)^2/4$ and, since two cliques of orders $n-q,q$ meeting in one vertex have fewer than $e'$ edges, $q'\le q-1$. This proves \eqref{del} and gives $f'\le f<T'$.
	
	As $q$ starts below $n/2$ and strictly decreases, the terminal graph retains at least half the vertices. Reuse $G,n,e,q,j,T,f$ for this graph and its parameters. We now have $\delta\ge q$. Every cut with at least two vertices on each side contains two disjoint edges. Otherwise all crossing edges meet one vertex. Removing it leaves a smaller side of order $b\ge1$, so $e\le\binom{n-b}2+\binom{b+1}2$. Thus $b<q$, although each vertex on this side has degree at most $b$ in $G$.
	
	\subsubsection{The partition}\label{red}
	Along any sequence of terminal graphs with $n\to\infty$, we will find, after passing to a subsequence, a partition $V=A\cup L$ with
	\[
	|L|=t=q-s=o(n),\qquad \miss(A)\le sn+o(n),\qquad
	\delta(G[A])=\Omega(n)
	\]
	for some fixed integer $s\ge0$. This gives paths of all lengths from $3$ to $2k+1$ between any two distinct vertices of $A$ within $G[A]$. Indeed, the two available neighborhoods have an edge between them, giving length three. Here and below we use the fact that two sets of sizes $a,b$ with no edge between them account for at least $(ab-\min\{a,b\})/2$ missing edges, by counting ordered pairs. If $s=0$, then $\miss(A)=o(n)$ also gives paths of length two.
	
	It suffices to find $t=q+O(1)=o(n)$ with $e(A,L)=o(n)$ and $\delta(G[A])=\Omega(n)$. Indeed, by \eqref{jq},
	\[
	\miss(A)\le M-t(n-t)+e(A,L)
	\le (q-t)(n-q-t)+o(n)=(q-t)n+o(n).
	\]
	We can take $q-t$ constant on a subsequence, and it must be nonnegative. For bounded $q$, fix its value and take limits of the $q+1$ smallest degrees divided by $n$. At most $q$ of these limits vanish, since $M<qn$. The vertices with zero limit form the desired $L$.
	
	\para{Excluding $q/n\to1/2$}
	We now take $q\to\infty$ and $q/n\to\beta$. If $\beta=1/2$, then $e=n^2/4+o(n^2)$, $\delta\ge n/2-o(n)$ and $f<T=n^2/8+o(n^2)$. Take the two sets of Lemma~\ref{half}. Within either set all edges are pairwise compatible by the common-neighbor bound. If there is just one mixed vertex, assign the other vertices as in Section~\ref{common} and apply Lemma~\ref{mixed} to obtain $f\ge T$.
	
	If at least two vertices $z,w$ are mixed, take all edges of the second set and those edges of the first with one end adjacent to $z$ and the other to $w$. For a pair from different sets use these adjacencies and join the ends of the second edge to $z,w$ in $2,2k-5$ steps through the second set. Each choice is possible since $z,w$ have linearly many neighbors there. This gives $n^2/8+\Omega(n^2)$ pairwise compatible edges.
	
	If there is no mixed vertex, assign the remaining vertices to the two sets and fix two disjoint crossing edges. In each part take all edges between common neighbors of the two fixed ends in that part. For a pair from different parts use the crossing edges and join the four pairs of ends within the parts in $1,1,1,2k-6$ steps. This gives $n^2/4-o(n^2)$ pairwise compatible edges. Both counts contradict $f<T$.
	
	\para{A pair with no available path of length four}
	Hence $\beta<1/2$. By Buci\'c, Chen and Ma~\cite[Lemma~3.1]{bcm}, there is a set of at least $n/2+\sqrt{e-n^2/4+n/2}$ vertices at pairwise distance at most three. Its complement has size at most $q$, by integrality and the definition of $q$. Any two edges meeting this set lie on a path of length at most five, by joining their endpoint sets with a shortest path. Extend it to length $2k-3$ using $\delta\ge q\to\infty$. If we could always close such a path by four more edges, all edges meeting the set would be pairwise compatible, giving $f\ge e-\binom q2$.
	
	Thus for some path with ends $x,y$ and vertex set $S$ of order $2k-2$, no $x,y$-path of length four has interior outside $S$. Choose $X\subseteq N(x)\setminus S$ and $Y\subseteq N(y)\setminus S$ of size $p=q-2k$ each, and let $R=X\cup Y$. Every vertex outside $S$ has at most one neighbor in $X$ or at most one in $Y$, since distinct neighbors in the two sets would give the forbidden path. Thus each vertex outside $S$ misses at least $p-2$ other vertices in $R$. Counting missing edges inside $R$ with weight one half at each end, this accounts for at least
	\[
	(p-2)(n-|S|-|R|/2)\ge p(n-p)-O(n)=M-O(n)
	\]
	missing edges. In particular only $O(n)$ are missing inside $V\setminus(S\cup R)$. By symmetry at least half of this latter set, say $W$, have at most one neighbor in $Y$. Then $|W|=\Omega(n)$, and only $O(n)$ edges are missing between $W$ and $X\setminus Y$, since each vertex in $W$ already misses at least $p-1$ vertices of $Y$.
	
	From $V\setminus(S\cup Y)$ remove the $O(1)$ vertices missing more than $|W|/10$ neighbors in $W$. Denote the remaining set by $C$ and put $D=V\setminus C$. Thus $|D|=q+O(1)$ and every pair in $C$ has $\Omega(n)$ common neighbors in $C$.
	
	\para{The degrees into $C$}
	Let $K=100(2k+1)$. Take the family $\mathcal E$ of all edges in $G[C]$ and all edges from $C$ to vertices of $D$ with at least $K$ neighbors in $C$. For disjoint edges, join their ends in $C$ in two steps and their other ends in $2k-3$ steps, entering $C$ at either end if necessary. For incident edges join the free ends in $2k-1$ steps. The common neighbors in $C$ suffice in both cases. Thus
	\[
	T>f\ge|\mathcal E|\ge e-e(G[D])-K|D|=T+\miss(D)-O(q).
	\]
	In particular $\miss(D)=O(q)$. Let $U=\{u\in D:d_D(u)\ge q/2\}$ and $H=D\setminus U$. Then $|H|=O(1)$ and $d_C(h)\ge q/2$ for $h\in H$. As $\delta(G[U])=\Omega(q)$ and $\miss(U)=O(q)$, the same neighborhood count as for $A$ gives paths in $G[U]$ of every required length at least three. Hence its edges are pairwise compatible, using joining lengths $3,2k-4$ for disjoint edges and $2k-1$ for incident edges.
	
	Put $F=n+e(C,U)$. Then $\miss(C)=O(F)$ since $\binom{|C|}2+\binom{|D|}2=e+O(n)$ and $|H|=O(1)$. Choose $v,w\in U$ of largest and second largest degree into $C$. Passing to a subsequence on which $F/q$ has a finite or infinite limit, we show that
	\[
	d_C(w)=O(F/q),\qquad e(C,U\setminus\{v\})=O(q)+o(F).
	\]
	For each bound we argue by adding $\Omega(q^2)$ edges $ab$ of $G[U]$ to $\mathcal E$ while discarding $o(q^2)$ edges, contradicting $|\mathcal E|\ge T-O(q)$. In the first argument $a,b$ enter $C$ via distinct prescribed neighbors in $U\setminus\{a,b\}$, and in the second they enter directly. In either case the number of choices for the first vertex in $C$ tends to infinity. Thus $ab$ is compatible with every $cu\in\mathcal E$ with $c\in C,u\in U$. If $u\notin\{a,b\}$, join one end to $c$ in four steps by the indicated route avoiding $u$ (at least one of $v,w$ differs from $u$), and the other to $u$ in $2k-5$ steps in $U$ avoiding that route. If $u$ is an end, join the other end to $c$ in $2k-1$ steps.
	
	First suppose $qd_C(w)/F\to\infty$. Take the edges $ab$ in $G[U\setminus\{v,w\}]$ with $av,bw\in E$. There are $\Omega(q^2)$ by the minimum degree and missing-edge bounds in $U$. Call $c\in C$ exceptional if it has fewer than $K$ common neighbors in $C$ with $v$ or $w$. Such a vertex misses at least $d_C(w)-K$ neighbors there, so only $O(F/d_C(w))=o(q)$ vertices are exceptional. Discard edges between exceptional vertices and from them to $H$. For a remaining edge in $G[C]$ or from $C$ to $H$, join $a$ via $v$ to a nonexceptional end in $C$ in three steps. Join $b$ via $w$ to the other end in $2k-4$ steps. After reaching $w$ we have at least three steps left. For an end $h\in H$, three suffice because $d_C(w)d_C(h)/F\to\infty$ guarantees an edge between their available neighborhoods in $C$. For longer paths join chosen neighbors inside $C$. This proves the first bound.
	
	For the second bound we need only consider $F/q\to\infty$. If $e(C,U\setminus\{v\})\ge\varepsilon F$ for fixed $\varepsilon>0$, then the vertices $a\in U\setminus\{v\}$ with $d_C(a)\ge\varepsilon F/(3q)$ account for at least $\varepsilon F/2$ such edges. By the first bound there are $\Omega(q)$ of these vertices. Take all $\Omega(q^2)$ edges $ab$ among them. After taking limits of $d_C(h)/q$ for $h\in H$, discard the $O(q)$ edges from $C$ to those $h$ for which the limit is finite. For any remaining edge in $G[C]$ or from $C$ to $H$, join $a$ to one end in three steps, choosing the end $h\in H$ if present, and $b$ to the other in $2k-4$ steps. The three-step path to $h$ exists as before, since $d_C(a)d_C(h)/F\to\infty$. This proves the second bound.
	
	\para{Finishing the partition}
	Since $d_C(v)\le n$, the bounds give $F=O(n)$ and $e(C,U\setminus\{v\})=O(q)+o(n)$. Start with $C$ and add those vertices of $H\cup\{v\}$ for which $d_C/n$ has positive limit, taking a subsequence as necessary. Call the resulting set $A$ and its complement $L$. Then $t=|L|=q+O(1)$, $\delta(G[A])=\Omega(n)$ and $e(A,L)=O(q)+o(n)$. Thus $q=o(n)$ gives exactly the desired partition.
	
	Suppose instead that $\beta>0$. Now $H\subseteq A$, and the second largest degree into $C$ in $U$ is bounded. Hence every vertex of $L$ has $o(n)$ neighbors in $A$ and misses only $o(n)$ vertices in $L$. Also $\miss(A)=O(n)$. Call a vertex of $A$ typical if it misses at most $\sqrt n$ neighbors there. All but $O(\sqrt n)$ are typical, and each typical vertex has linearly many common neighbors with every other vertex of $A$.
	
	For disjoint crossing edges $xy,x'y'$ with $x,x'\in A$, suppose $x$ misses only $o(n)$ vertices of $A$. Take edges between typical neighbors of $x$ and edges between common neighbors of $y,y'$ in $L$, avoiding the four fixed vertices. To pair edges on opposite sides use the two crossing edges, two single edges in $L$ and paths of lengths $1,2k-6$ in $A$ to $x,x'$, respectively. This gives $e-o(n^2)>T$ pairwise compatible edges. Thus all $A$-ends of crossing edges in such matchings miss at least $\varepsilon n$ neighbors in $A$ for some fixed $\varepsilon>0$, or a subsequence would give the preceding contradiction. There are only $O(1)$ such vertices. A crossing edge in no such matching must meet both edges of a fixed matching, so there are at most two.
	
	Yet $e(A,L)=\Omega(n)$. For $t\le q$ each vertex of $L$ has a neighbor in $A$ by minimum degree, and for $q<t<n/2$ we have $e(A,L)\ge e-\binom{n-q}2-\binom q2=q+j$. Thus some $z\in A$ has $\Omega(n)$ neighbors in $L$. Fix a crossing edge $xy$ with $x\in A\setminus\{z\}$ and $y\in L$. Avoiding $x,y,z$, take all edges between typical vertices of $A$ and all edges in $G[L]$ with one end adjacent to $z$ and the other to $y$. For a pair on opposite sides, use these adjacencies and $xy$, joining the ends in $A$ to $z,x$ in $2,2k-6$ steps. This gives $e(G[A])-o(n^2)+\Omega(n^2)>T$ pairwise compatible edges, since $e(G[A])=T+O(n)$. This final contradiction proves the partition assertion.
	
	\subsection{Counting compatible edges in the terminal graph}\label{terminal}
	
	Use the partition $V=A\cup L$ from Section~\ref{reduce}, with $t=|L|=q-s$. We shall prove that $f<T$ implies
	\begin{equation}\label{endclaim}
		1\le j\le q\le4,\qquad T-f\le 2q-1-\binom q2.
	\end{equation}
	
	\para{Joining paths}
	Among $s+1$ disjoint pairs in $A$, some pair has at least $n/(3s+3)$ common neighbors in $A$. Otherwise, counting missing edges incident with each pair and allowing for double counting among their ends gives
	\[
	\miss(A)\ge(s+1)(|A|-2)-n/3-\binom{2s+2}2
	=(s+2/3)n-o(n),
	\]
	contrary to the reduction.
	
	Consider two paths with ends in $A$, distinct unordered pairs of ends and disjoint interiors outside $A$. Either path may be an edge in $G[A]$. If they share an end, their union can be completed to a $C_{2k+1}$ whenever their total length is at most six, or seven if $s=0$. Indeed, any path of such length with both ends in $A$ can be closed in $G[A]$ while avoiding all its internal vertices. If the four ends are distinct, match the ends of one path to those of the other. A total length of at most three leaves at least six edges for the two joining paths, so both can have length at least three. We can allow total length four when $s\le1$, or five when $s=0$, since the count above allows a two-edge path for one or both matched pairs, respectively.
	
	Partition $L$ into $S,D,H$ according as a vertex has one, two or at least three neighbors in $A$. This exhausts $L$, since $\delta\ge q$ gives
	\[
	d_A(u)\ge s+1+(t-1-d_L(u))\qquad(u\in L).
	\]
	Thus vertices of $S$ see all other vertices of $L$, and those of $D$ miss at most one. To attach distinct neighbors in $A$ to the ends of a nontrivial path in $L$, one end with at least two choices suffices. If the resulting unordered pair is forced, it is precisely the neighborhood in $A$ of that end. Indeed, fixing the opposite neighbor allows every other choice at this end.
	
	\para{Edges meeting $A$}
	Start with $E(G[A])$ and all edges between $H$ and $A$. Each $au$ with $u\in H$ and $a\in A$ extends through $u$ to a two-edge path with two or more choices for its other end. Thus we can pair it with any edge of $G[A]$. Two such edges $au,bv$ with $u=v$ already form a path. For $u\ne v$ and $s\le1$, extend both to two-edge paths with different pairs of ends and apply the joining argument.
	
	For $s\ge2$, if $N_A(u)$ and $N_A(v)$ intersect, we can make the paths share exactly one end. For $a=b$ choose distinct other ends. Otherwise use any common neighbor outside $\{a,b\}$, or, by symmetry, use $cua,avb$ if $a\in N_A(v)$, choosing $c\notin\{a,b\}$. If the neighborhoods are disjoint, match $s+1$ pairs between them, including $(a,b)$. Choose a second pair $(c,d)$ so that one of these two pairs has at least $n/(3s+3)$ common neighbors in $A$. Join $auc$ and $bvd$ along the pairs by paths of lengths two and $2k-5$, using the shorter path for that pair.
	
	If $D\ne\varnothing$, then $s\le1$. First suppose $H\ne\varnothing$ and some edge joins $H$ to $D\cup S$. We can include all edges between $D$ and $A$. The same argument applies unless a path $aub$ through $u\in D$ must be paired with $ab$ or a path $avb$ through another $v\in D$. In this event reroute one prescribed edge $au$ through $L$ to $H$, then to a vertex of $A\setminus\{a,b\}$. Use a direct edge to $H$ from either prescribed vertex of $D$ if possible. Otherwise $s=0$, $|H|=1$ and each prescribed vertex sees every other vertex of $L$ except the vertex in $H$. Go via a neighbor of that vertex in $D\cup S$. The new path shares just one end with the other path and their total length is at most six.
	
	Still assuming $D\ne\varnothing$, suppose no edge joins $H$ to $D\cup S$. Leave the case $s=0$, $H=\varnothing$ for the next step. Then $G[L]$ consists of a clique $D$ of order $d=q-1$ and at most one isolated vertex in $H$. Indeed, for $s=1$ we have $S=\varnothing$ and every vertex in $D$ sees all other vertices in $L$, so $H=\varnothing$. For $s=0$ we have $H\ne\varnothing$, so $S=\varnothing$ and the unique nonneighbor in $L$ of each vertex in $D$ is the sole vertex in $H$. Fix $z\in D$, omit from $G[A]$ the edge on $N_A(z)$ if present, and add the whole star at $z$. Two star edges lie on a path of length at most four with distinct ends in $A$. For one star edge a path of length at most three suffices, and the only possible forced pair is $N_A(z)$. This gives compatibility with the retained edges of $G[A]$ and with those from $H$ to $A$, since in the latter case $s=0$ and we can vary the ends at $H$. We obtain at least $e(G[A])+e(A,H)-1+(d+1)=T$ edges, a contradiction.
	
	Consequently for $s\ge1$ all edges meeting $A$ can be retained, since $S=\varnothing$. This gives $f\ge e-e(G[L])\ge T$, so $s=0$.
	
	\para{Vertices with only one neighbor in $A$}
	Put $p=|S|$, $d=|D|$ and $m=\miss(L)$. As $t=q$, we have
	\begin{equation}\label{countL}
		T=e(G[A])+e(A,H)+p+2d-m,\qquad
		j=e(A,L)-q-m-\miss(A)>0.
	\end{equation}
	For $p>0$ fix $u\in S$ and write $a_v$ for the neighbor of $v\in S$ in $A$, with $a=a_u$. We shall add the edges $au,uz$ and all edges of $G[S]$ in two situations.
	\begin{itemize}
		\item If $H\ne\varnothing$, we have retained all edges of $G[A]$ and
		all edges from $D\cup H$ to $A$. By \eqref{countL} this suffices if $p=0$. Otherwise take $z\in H$ and omit $az$ if present. The net gain after the additions is at least $1+\binom p2\ge p$, giving $f\ge T$.
		\item If $H=\varnothing$, $D=\{z\}$ and $p>0$, start with $G[A]$ minus
		the possible edge on $N_A(z)$ and just one edge $zb$ with $b\in N_A(z)\setminus\{a\}$. The two-edge path through $z$ justifies this initial choice.
	\end{itemize}
	
	Use $auzb'$ with $b'\in N_A(z)\setminus\{a\}$ for $au,uz$. To include a retained crossing edge at $z$, prescribe $b'$ accordingly. Against an edge in $G[A]$ we can avoid its pair of ends, since the only possible forced pair is $N_A(z)$ in the second case. Against a crossing edge at another vertex of $D\cup H$, we have $z\in H$ and can again vary $b'$ to avoid the pair of ends of the two-edge path through that vertex.
	
	Two edges in the clique $G[S]$ lie on a path there of length at most three. Extend one end to $z$ if necessary to attach distinct neighbors in $A$. To pair $vw\in E(G[S])$ with an edge of $G[A]$, use $a_w w v z b'$ with $b'$ chosen as above with $a_w$ in place of $a$. For all remaining pairs take a path $P$ in $G[S]$ of length at most two from $u$ through the prescribed edge to some $v$. Use $aPzb'$ for $au$ and $b'zPa_v$ for $uz$, choosing $b'$ distinct from the other end. For a retained crossing edge $wc$, $w\in D\cup H$, use $aPwc$ if $c\ne a$. If $c=a$, then $w\ne z$ and $z\in H$. Choose $c'\in N_A(w)\setminus\{a\}$ and $b'\in N_A(z)\setminus\{a,c'\}$. Close $b'zP^{-1}awc'$, of length $\ell(P)+5\le7$, by a path in $G[A]$ avoiding $a$. Here $P^{-1}$ is the reverse of $P$.
	
	\para{The remaining family}
	We now have $H=\varnothing$, so \eqref{countL} gives
	\begin{equation}\label{smallj}
		p+d=q,\qquad 1\le j=d-m-\miss(A)\le d,\qquad T=e(G[A])+q+d-m.
	\end{equation}
	If $d=1$, then $m=0$. For $q=1$ omit only the possible edge on $N_A(z)$, where $D=\{z\}$. For $q\ge2$ the second case above gives at least $e(G[A])+\binom{q-1}2+2$ edges, so $T-f\le2q-2-\binom q2$. This proves \eqref{endclaim} in both cases.
	
	Suppose $d\ge2$. For any $z\in D$ with $N_A(z)=\{\alpha,\beta\}$ take
	\[
	\mathcal P_z=(E(G[A])\setminus\{\alpha\beta\})
	\cup E(G[L])\cup\{z\alpha,z\beta\}.
	\]
	The missing edges in $L$ form a matching in $D$. Any edge in $G[L]$ lies on a path of length at most two from $z$, ending in $D$ whenever the edge meets $D\setminus\{z\}$. Indeed, a vertex in $S$ sees $z$ and of two ends in $D$ at least one sees $z$ if neither is $z$. Attaching distinct neighbors in $A$ gives compatibility with $G[A]-\alpha\beta$, since only $\{\alpha,\beta\}$ can be forced. For compatibility with $z\alpha$ or $z\beta$, we may prescribe the neighbor at $z$ if the path ends in $D$. If it ends in $S$, first extend to an unused vertex of $D$, which exists since the path so far uses only $z$ from $D$. The path $\alpha z\beta$ itself deals with the edges from $z$ to $A$.
	
	For two disjoint edges of $G[L]$, leave a vertex of $D$ as an end if possible, joining its partner to an available end of the other edge. Two incident edges already form a path. If both ends lie in $S$, extend one end to an unused vertex of $D$, since at most one vertex of $D$ has been used. The path now admits distinct neighbors in $A$ at its ends and has length at most six after attaching them. Thus $\mathcal P_z$ is pairwise compatible, and
	\begin{equation}\label{losslong}
		T-f\le T-|\mathcal P_z|\le q+d-1-\binom q2\le2q-1-\binom q2.
	\end{equation}
	This proves \eqref{endclaim}, since the last bound is nonpositive for $q\ge5$. For $q=3,4$ equality in the last bound on $T-f$ requires $L=D$. The conclusion holds for all sufficiently large terminal graphs, since otherwise the reduction applies to a subsequence of exceptions.
	
	\subsection{Restoring the deleted vertices}
	
	Return to the original parameters and mark terminal ones by a subscript $*$. Along the deletion process $f$ never increases and $T$ never decreases, so \eqref{endclaim} gives $0\le T_*-T\le1$. A step with $q'\le q-2$ would give $T'-T\ge q'\ge1$ by \eqref{del}, forcing $q'=1$. Then $e'>\binom{n-2}2+1$, so the new graph has minimum degree at least two and is terminal. But its deficit would be at least two, contrary to
	\eqref{endclaim}. Thus at each step
	\[
	q'=q-1,\qquad j'=j+1+(T'-T),\qquad T'-T=q-1-b.
	\]
	With no deletion, \eqref{endclaim} already suffices. If there are $a\ge1$ deletions, then
	\[
	q=q_*+a,\qquad 2\le j+a\le j_*=j+a+T_*-T\le q_*\le4 .
	\]
	In particular $j\le q$. If $q_*=2$ we have $q=3$ and $f\ge T-2$, as required. For $q_*=3$ and $a=1$ we need $f\ge T-1$, already true unless $T_*=T$ and $T_*-f_*=2$. For $q_*=3$ and $a=2$ we have $T_*=T$ and $j_*=3$, so \eqref{smallj} forces $G[L]$ to be a triangle with $L=D$. Finally $q_*=4$ forces $T_*=T$ and $T_*-f_*=1$.
	
	In every outstanding case, $L=D$, $T_*=T$ and the $i$th vertex restored has degree $q_*+i-1$ upon restoration, hence at least three neighbors in the terminal graph. By \eqref{losslong}, it suffices to add one edge to some $\mathcal P_z$ while preserving pairwise compatibility, or two edges when $q_*=3$ and $a=2$. We may use the terminal joining paths, since all terminal edges remain present.
	
	If a restored vertex $x$ has at least three neighbors in $A$, take two edges from $x$ to $A$. They form a path, and either can be extended through $x$ to a two-edge path whose ends differ as an unordered pair from any prescribed pair. Every edge of $\mathcal P_z$ lies on a path of length at most three with ends in $A$ and interior in $L$, so the joining argument applies.
	
	Otherwise choose $z\in W=N_L(x)$ and add $xz$. If possible, add $xw$ as well for $w\in W\setminus\{z\}$. Use $zx$ if $|W|=1$ and $zxw$ otherwise. Both ends have at least two neighbors in $A$, so only $N_A(z)$ can be forced. This gives compatibility with all retained edges of $G[A]$ and between the new edges. To include a prescribed edge from $z$ to $A$, fix its end in $A$ first.
	
	To pair a new edge $xi$ with $uv\in E(G[L])$, start with $xi$ and traverse $uv$ within three steps, since $i$ misses at most one vertex of $L$ other than itself. If $x$ has no neighbor in $A$, then $|W|\ge3$ and we prepend an unused vertex of $W$ if possible. The only obstruction is $W=\{i,u,v\}$ with all three vertices distinct, when we use $ixuv$ instead. In all cases we can now attach distinct neighbors in $A$ and close the path.
	
	If we need two edges and neither restored vertex alone supplies both, then $G[L]$ is a triangle and $x,y$ have two neighbors each in $A$ and just one each in $L$, say $z,w$. Add $xz,yw$ to $\mathcal P_z$. Use $xzwy$ if $z\ne w$ and $xzy$ otherwise, attaching distinct neighbors in $A$. For $yw$ alone use $zwy$ or $zy$ as above for $xz$. The argument for $uv\in E(G[L])$ is unchanged.
	
	Thus \eqref{endclaim} holds for the original graph. By \eqref{jq} this gives precisely the lower bound in Theorem~\ref{mainlong}, attained by the constructions in Section~\ref{constructions}.
	
	\subsection{An explicit bound on the order}\label{explicitlong}
	
	For each $q$, the formula holds if $n\ge200q^3+100q(2k+1)$. Indeed, the terminal parameters then satisfy $n\ge100q^3+50q(2k+1)$, since at least half the vertices remain and $q$ never increases. We can obtain the requisite paths directly. Let $L$ consist of the vertices of degree less than $n/(3q)$. Any $r$ of them account for at least $r(n-1-n/(3q))-\binom r2$ missing edges. For $r=q+1$ this exceeds $q(n-q-1)>M$. Thus $t=|L|\le q$, and taking $r=t$ gives $\miss(A)\le sn+n/3$ for $A=V\setminus L$ and $s=q-t$.
	
	Each end in $A$ has at least $n/(3q)-q$ neighbors there. Even excluding both ends and $4(2k+1)$ other vertices leaves at least $n/(5q)$ choices, since $2n/(15q)>q+2+4(2k+1)$. If no edge joined the available neighborhoods we would have at least $\tfrac12(n/(5q))(n/(5q)-1)>qn$ missing edges. This gives paths of length three and all required longer paths by greedy extension at one end. The count at the start of Section~\ref{terminal} still gives the common-neighbor bound, since $(s+1)(t+2)+\binom{2s+2}2\le3(q+1)^2<n/3$ and $n/(3s+3)>4(2k+1)$. Hence the counting and restoration arguments apply. In particular, $n\ge12800+400(2k+1)$ suffices for the ten exceptions. Excluding further exceptions over the full range of $e$ still uses Section~\ref{red}.
	
	\section{Extremal constructions}\label{constructions}
	We complete both proofs by constructing colorings that attain the stated bounds. In each construction we may delete edges of unique colors without affecting the saving.
	
	\subsection{Two cliques}
	Two cliques of orders $n-q+1$ and $q$ meeting in one vertex have at least $e$ edges by the definition of $q$. Delete edges from the larger clique until it has $T$ edges. Since $T>\binom{n-q}2+q\ge\binom q2$, we can color its edges distinctly and reuse a different one of these colors on each edge of the smaller clique. Every cycle lies in a single clique, so this saves $\binom q2$ colors.
	
	For $1\le j\le q\le4$ take instead two cliques of orders $n-q$ and $q+2$ sharing an edge $ab$. They have $e+q-j$ edges by \eqref{jq}. Let $L$ consist of the $q$ other vertices of the smaller clique. Give $ab$ and the edges from $a$ to $L$ one color, the edges from $b$ to $L$ a second color, and every remaining edge its own color. Since $q+2<2k+1$, a $C_{2k+1}$ meeting $L$ traverses a single $a,b$-path through $L$ and avoids $ab$. Thus every such cycle is rainbow and the saving is $2q-1$. Delete $q-j$ uniquely colored edges of the larger clique. The improvement over the first construction is $2q-1-\binom q2$, namely $1,2,2,1$ for $q=1,2,3,4$. By \eqref{jq} these are precisely the ten exceptions in Theorem~\ref{mainlong}.
	
	For $C_7$, taking $q=j=1$ and $q=j=2$ saves one color at $M=n-3$ and three at $M=2n-8$, respectively. In the second graph write $L=\{u,v\}$ and choose $p,p'$ in the larger clique outside $\{a,b\}$. Delete the four edges between $\{a,b\}$ and $\{p,p'\}$. Now $uv$ and $pp'$ may share a color. A seven-cycle through $uv$ must use an $a,b$-path of length four in the larger clique, and such a path through $pp'$ would put $p$ or $p'$ next to $a$ or $b$. This saves four colors at $M=2n-4$. Further deletions give the full indicator term in Theorem~\ref{main7}, since only a bounded number of edges have repeated colors.
	
	\subsection{Five cliques}
	Take disjoint cliques $V_i$ of orders $x_i$ as in the definition of $S_5$ and join consecutive cliques completely, as in~\cite[Theorem~1.3]{plasma} but allowing unequal sides. The missing edges run between $V_1\cup V_2$ and $V_4\cup V_5$, or between $V_3$ and $V_1\cup V_5$. Thus their number is $(x_1+x_2)(x_4+x_5)+x_3(x_1+x_5)\le M$.
	
	As $x_4\ge x_1$ and $x_2\ge x_5$, pair every edge of $V_1$ with a distinct edge of $V_4$, and every edge of $V_5$ with a distinct edge of $V_2$. Pair as many edges between $V_1$ and $V_2$ as possible with edges between $V_4$ and $V_5$, giving $\min\{x_1x_2,x_4x_5\}$ further pairs. Give each pair and each unpaired edge its own color. In each pair the sums of the part indices of the two ends differ by six. Since a step changes the part index by at most one, the two paths joining these edges on a cycle have total length at least six. Thus the cycle has length at least eight.
	
	Each pair uses one edge on either side of $V_3$. Hence at most $2\binom{\lfloor n/2\rfloor}2<n^2/4$ edges are paired, so we can delete unpaired edges until exactly $e$ edges remain. Maximizing the number of pairs now gives the saving $S_5$, completing the proof of Theorem~\ref{main7}.
	
	\subsection{Evaluating \texorpdfstring{$S_5$}{the five-clique formula}}
	Fix $a=x_1+x_2$ and $b=x_4+x_5$, with $a\ge b$ by symmetry, $x_3=n-a-b\ge2$ and $ab\le M$. For $w=x_1+x_5$ the objective becomes
	\[
	\binom w2+\min\{(a-w)x_1,(b-w)x_5\},\qquad
	w\le\min\{b,\lfloor(M-ab)/x_3\rfloor\}.
	\]
	We may take $w$ at this upper bound. Indeed, increasing $x_1$ by one at the expense of $x_2$ while $w$ is below it increases the two alternatives by $a-x_1-1$ and $x_1$, both nonnegative. If $w=b$, any split works. Otherwise the two affine functions of $x_1$ in the minimum have opposite slopes, so we need only round their intersection $w(b-w)/(a+b-2w)$ up and down. This takes constant time for each of the $O(n^2)$ choices of $a,b$.
	
\section*{Declarations}

\noindent \textbf{Conflict~of~interest}:
The authors declare that they have no known competing financial interests or personal relationships that could have appeared to influence the work reported in this paper.

\noindent \textbf{Data~availability}:
Data sharing is not applicable to this paper as no datasets were generated or analyzed during the current study.

\noindent \textbf{AI~usage}:
The authors used ChatGPT (OpenAI) to assist with language editing and the refinement of the presentation of the manuscript. The authors carefully reviewed and revised all AI-assisted text and take full responsibility for the content of the manuscript.


\begin{thebibliography}{9}
		\raggedright
		\bibitem{bcm}
		M. Buci\'c, K. Chen and J. Ma,
	  On a maximal anti-Ramsey conjecture of Burr, Erd\H{o}s, Graham, and S\'os,
		\emph{J. Combin. Theory Ser. B} \textbf{183} (2027), 53--71.
		
		\bibitem{begs}
		S. A. Burr, P. Erd\H{o}s, R. L. Graham and V. T. S\'os,
		 Maximal antiramsey graphs and the strong chromatic number,
		\emph{J. Graph Theory} \textbf{13} (1989), 263--282.
		
		\bibitem{walks}
		C. Davis, with OpenAI Codex,
		\href{https://itsdavis.com/solved-conjectures/results/rainbow-seven-cycle/walks/}{The sharp density curve for seven-cycles},
		online research note, 12 December 2026,
		\url{https://itsdavis.com/solved-conjectures/results/rainbow-seven-cycle/walks/}.
		
		\bibitem{exact}
		C. Davis, with OpenAI Codex,
		\href{https://itsdavis.com/solved-conjectures/results/rainbow-seven-cycle/exact/}{The exact minimum and all extremal graphs for odd cycles near the threshold},
		online research note, 12 December 2026,
		\url{https://itsdavis.com/solved-conjectures/results/rainbow-seven-cycle/exact/}.
		
		\bibitem{plasma}
		Plasma AI, The seven-cycle case of the maximal anti-Ramsey conjecture,
		preprint, 2026,
		\url{https://github.com/plasma-ai/erdos-809/blob/main/paper/c7_threshold.pdf}.
		
		\bibitem{sh}
		A. Shahab, The Burr--Erd\H{o}s--Graham--S\'os conjecture for the seven-cycle,
		preprint, 2026,  arXiv:2609.38286.
		
		\bibitem{sz}
		E. Szemer\'edi, Regular partitions of graphs,
		in \emph{Probl\`emes combinatoires et th\'eorie des graphes} (Orsay, 1976),
		Colloq. Internat. CNRS \textbf{260}, CNRS, Paris, 1978, 399--401.
	\end{thebibliography}
\end{document}